\documentclass[hidelinks,onefignum,onetabnum]{siamart220329}

\usepackage{amsfonts,amsmath,amssymb}
\usepackage{booktabs}
\usepackage{enumitem}
\usepackage{graphicx}
\usepackage[figuresleft]{rotating}
\usepackage{algorithm,algorithmic}
\usepackage{placeins}
\usepackage{tikz}

\makeatletter
\AtBeginDocument{%
  \def\refstepcounter@noarg#1{%
    \cref@old@refstepcounter{#1}%
    \cref@constructprefix{#1}{\cref@result}%
    \@ifundefined{cref@#1@alias}{\def\@tempa{#1}}{\def\@tempa{\csname cref@#1@alias\endcsname}}%
    \protected@edef\cref@currentlabel{[\@tempa][\arabic{#1}][\cref@result]%
      \csname p@#1\endcsname\csname the#1\endcsname}}%
  \def\refstepcounter@optarg[#1]#2{%
    \cref@old@refstepcounter{#2}%
    \cref@constructprefix{#2}{\cref@result}%
    \@ifundefined{cref@#1@alias}{\def\@tempa{#1}}{\def\@tempa{\csname cref@#1@alias\endcsname}}%
    \protected@edef\cref@currentlabel{[\@tempa][\arabic{#2}][\cref@result]%
      \csname p@#2\endcsname\csname the#2\endcsname}}%
}
\makeatother

\newcommand{\R}{\mathbb{R}}
\newcommand{\vect}{\operatorname{vec}}
\newcommand{\diag}{\operatorname{diag}}

\newcommand{\supp}{\operatorname{supp}}
\newcommand{\ones}{\mathbf{1}}
\newcommand{\prodsym}[1]{\tikz[baseline=-0.55ex,line width=0.4pt]{\draw (0,0) circle (0.34em); \fill (0,0) circle (0.12em); #1}}
\newsavebox{\krbox}\newsavebox{\fsbox}
\AtBeginDocument{\sbox{\krbox}{\prodsym{\draw (0,-0.34em) -- (0,0.34em);}}\sbox{\fsbox}{\prodsym{\draw (-0.34em,0) -- (0.34em,0);}}}
\newcommand{\krsym}{\usebox{\krbox}}
\newcommand{\fssym}{\usebox{\fsbox}}
\newcommand{\prodsize}[1]{\mathchoice{\mkern1mu#1\mkern1mu}{\mkern1mu#1\mkern1mu}{\scalebox{0.72}{#1}}{\scalebox{0.55}{#1}}}
\newcommand{\kr}{\mathbin{\prodsize{\krsym}}}
\newcommand{\fs}{\mathbin{\prodsize{\fssym}}}
\newcommand{\had}{\ast}
\newcommand{\hdiv}{\oslash}
\newcommand{\zset}[1]{[#1]_0} %
\newcommand{\BigOp}[1]{\mathop{\vphantom{\sum}\mathchoice{\vcenter{\hbox{\Large$#1$}}}{\vcenter{\hbox{\large$#1$}}}{#1}{#1}}\displaylimits}
\newcommand{\BigBox}[1]{\mathop{\vphantom{\sum}\mathchoice{\vcenter{\hbox{\scalebox{1.44}{#1}}}}{\vcenter{\hbox{\scalebox{1.2}{#1}}}}{\vcenter{\hbox{\scalebox{0.72}{#1}}}}{\vcenter{\hbox{\scalebox{0.55}{#1}}}}}\displaylimits}
\newcommand{\BigKr}{\BigBox{\krsym}}
\newcommand{\BigFs}{\BigBox{\fssym}}
\newcommand{\BigHad}{\BigOp{\ast}}
\newcommand{\defletter}[2]{%
  \expandafter\newcommand\csname m#1\endcsname{\mathbf{#1}}%
  \expandafter\newcommand\csname v#1\endcsname{\mathbf{#2}}%
  \expandafter\newcommand\csname v#2\endcsname{\mathbf{#2}}}
\defletter{A}{a}\defletter{B}{b}\defletter{C}{c}\defletter{D}{d}\defletter{E}{e}\defletter{F}{f}\defletter{G}{g}
\defletter{H}{h}\defletter{I}{i}\defletter{J}{j}\defletter{K}{k}\defletter{L}{l}\defletter{M}{m}\defletter{N}{n}
\defletter{O}{o}\defletter{P}{p}\defletter{Q}{q}\defletter{R}{r}\defletter{S}{s}\defletter{T}{t}\defletter{U}{u}
\defletter{V}{v}\defletter{W}{w}\defletter{X}{x}\defletter{Y}{y}\defletter{Z}{z}
\newcommand{\mLambda}{\boldsymbol{\Lambda}}
\newcommand{\vLambda}{\boldsymbol{\lambda}}
\newcommand{\vAlpha}{\boldsymbol{\alpha}}
\definecolor{factorfill}{RGB}{214,232,252}\definecolor{corefill}{RGB}{254,238,140}\definecolor{tensorfill}{RGB}{214,245,222}
\newcommand{\vBeta}{\boldsymbol{\beta}}
\newcommand{\X}{\mathcal{X}}
\newcommand{\Xh}{\widehat{\mathcal{X}}}
\newcommand{\Tc}{\mathcal{T}}
\newcommand{\Ec}{\mathcal{E}}

\newcommand{\Gen}{\mathfrak{G}}
\newcommand{\Model}{\mathfrak{F}}
\newcommand{\Bin}{\mathfrak{B}}

\newsiamthm{conjecture}{Conjecture}
\newsiamremark{remark}{Remark}
\crefname{conjecture}{Conjecture}{Conjectures}
\crefname{remark}{Remark}{Remarks}
\crefname{appendix}{Appendix}{Appendices}
\Crefname{appendix}{Appendix}{Appendices}
\crefname{algorithm}{Algorithm}{Algorithms}

\headers{The Facet decomposition}{J. A. Duersch}
\title{The Facet Decomposition: Exponentially Many Terms, Containing CP at Equal Factor Storage}
\author{Jed A. Duersch\thanks{Universit\'e d'Artois, CNRS, CRIL UMR 8188, Lens, France.
  }}

\ifpdf
\hypersetup{
  pdftitle={The Facet Decomposition: Exponentially Many Terms, Containing CP at Equal Factor Storage}, %
  pdfauthor={J. A. Duersch}
}
\fi

\begin{document}
\maketitle

\begin{abstract}
The canonical polyadic (CP) decomposition grows its rank linearly with storage, since each rank-one term costs one column in every factor matrix.
The Facet decomposition builds each factor matrix as the face-splitting product of $p$ smaller matrices, its facets, and weights every term independently with a $p$-way core.
With $s$ stored columns per mode and facets of width $r$,
the general form gives $R=r^{s/r}$ terms, an upper bound on the rank, that is largest at $r=3$.
The ones-fixed form includes an implicit column of ones in every facet, increasing the count to $R=(r+1)^{s/r}$, now largest at $r=1$.
Binary Facet (BF) is this form with $r=1$, which gives $R=2^s$ terms.
Every Facet decomposition is a Hadamard polynomial in $s$ rank-one tensors.
BF is storage-optimal, independently weights composition over every subset of stored terms, and contains every other width at the same factor storage.
Truncating by degree gives a ladder of model families that each contain CP of rank $s$ at equivalent factor storage while controlling core storage.
Experiments on ten real data tensors compare BF with CP, Tucker, tensor train, and the Hadamard--Hitchcock decomposition.
Results show that BF sets part of the storage--quality frontier on nine of them (tensor train and Tucker lead on the tenth), with test losses up to $48\%$ below the next best family.
Further, the free core beats a rank-one core alternative at $170$ of $212$ matched points.
\end{abstract}



\section{Introduction}
\label{sec:intro}

A CP decomposition~\cite{Hitchcock1927,CarrollChang1970,Harshman1970,KoldaBader2009} of rank $R$ approximates a $d$-way tensor $\X\in\R^{n_1\times\cdots\times n_d}$ by
\begin{equation}\label{eq:cp}
  \Xh_i = \sum_{j=1}^{R} \lambda_j \prod_{m=1}^{d} \mA^{(m)}_{i_m,j}
\end{equation}
at every multi-index $i=(i_1,\dots,i_d)$.
Storing $s=R$ columns per mode, it includes $sn$ parameters in the factor matrices $\mA^{(m)}\in\R^{n_m\times s}$, where $n=\sum_m n_m$, and $s$ weights in the vector $\vLambda$.
Its number of terms grows only linearly with the storage.
Tucker decompositions~\cite{Tucker1966} untie terms from storage through a core tensor that weights every combination of one column from each mode's factor matrix,
and tensor trains~\cite{Oseledets2011} through a chain of three-way cores, one per mode, each linked to its neighbors in a chosen order of modes.
In both cases, the number of terms is a product of ranks over each mode, thus growing exponentially with the order $d$ of the tensor.

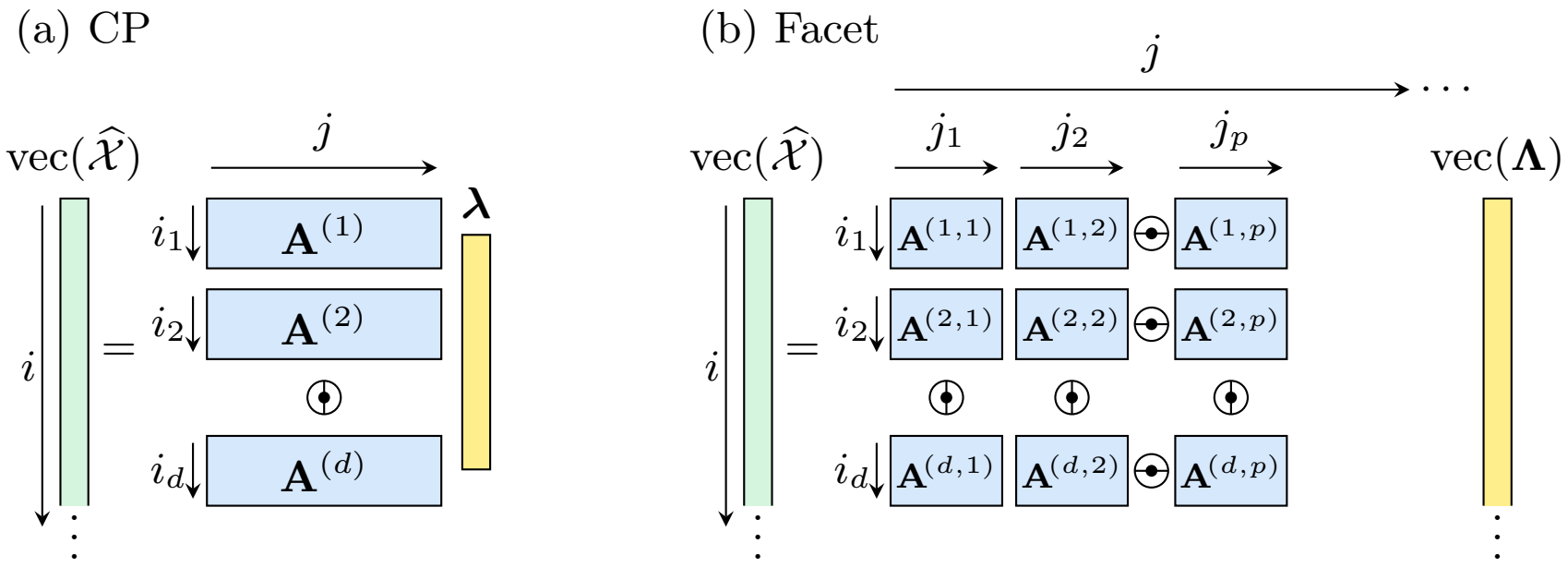
\begin{figure}[t]
\centering
\begin{tikzpicture}[x=1cm,y=1cm,>=stealth,font=\small]
  \def\rows{1/0/-0.5, 2/-0.65/-1.15, d/-1.7/-2.2}
  \def\La{1.68}\def\w{0.8}\def\Lb{3.75}\def\Lv{4.25}\def\ga{0.1}\def\gb{0.34}\def\xb{4.9}
  \foreach \xs in {0,\xb} {
    \begin{scope}[xshift=\xs cm]
      \fill[tensorfill] (-1.05,-2.2) rectangle (-0.85,0);
      \draw (-1.05,-2.2) -- (-1.05,0) -- (-0.85,0) -- (-0.85,-2.2);
      \node at (-0.95,-2.32) {$\vdots$};
      \node[above] at (-0.95,0) {$\vect(\Xh)$};
      \draw[->] (-1.18,-0.05) -- node[left,inner sep=1pt] {$i$} (-1.18,-2.35);
      \node at (-0.63,-1.1) {$=$};
      \foreach \m/\t/\b in \rows
        \draw[->] (-0.1,\t-0.05) -- node[left,inner sep=1pt] {$i_\m$} (-0.1,\b+0.05);
    \end{scope}
  }
  \node[anchor=west] at (-1.5,1.2) {(a) CP};
  \draw[->] (0.03,0.22) -- node[above] {$j$} (\La-0.03,0.22);
  \foreach \m/\t/\b in \rows {
    \draw[fill=factorfill] (0,\t) rectangle (\La,\b);
    \node at (\La/2,{(\t+\b)/2}) {$\mA^{(\m)}$};
  }
  \node at (\La/2,-1.425) {$\kr$};
  \draw[fill=corefill] (\La+0.15,-1.1+\La/2) rectangle (\La+0.35,-1.1-\La/2);
  \node[above] at (\La+0.25,-1.1+\La/2) {$\vLambda$};
  \begin{scope}[xshift=\xb cm]
    \node[anchor=west] at (-1.5,1.2) {(b) Facet};
    \draw[->] (0.03,0.78) -- node[above] {$j$} (\Lb-0.03,0.78);
    \node at (\Lb+0.26,0.78) {$\cdots$};
    \foreach \n/\x in {1/0, 2/{\w+\ga}, p/{2*\w+\ga+\gb}} {
      \draw[->] (\x+0.03,0.22) -- node[above] {$j_\n$} (\x+\w-0.03,0.22);
      \foreach \m/\t/\b in \rows {
        \draw[fill=factorfill] (\x,\t) rectangle (\x+\w,\b);
        \node[inner sep=0pt] at (\x+\w/2,{(\t+\b)/2}) {\scriptsize$\mA^{\!(\m,\n)}$};
      }
      \node at (\x+\w/2,-1.425) {$\kr$};
    }
    \foreach \m/\t/\b in \rows
      \node at (2*\w+\ga+\gb/2,{(\t+\b)/2}) {$\fs$};
    \fill[corefill] (\Lv,-2.2) rectangle (\Lv+0.2,0);
    \draw (\Lv,-2.2) -- (\Lv,0) -- (\Lv+0.2,0) -- (\Lv+0.2,-2.2);
    \node at (\Lv+0.1,-2.32) {$\vdots$};
    \node[above] at (\Lv+0.1,0) {$\vect(\mLambda)$};
  \end{scope}
\end{tikzpicture}
\caption{CP and the Facet decomposition as a matrix times a vector, for $d$ modes and, in (b), $p$ facets of a shared width $r$.
A product symbol in place of an ellipsis stands for the product along its row or column.
The Khatri--Rao product $\kr$ down each column multiplies one row from each mode, in every combination, so the rows of $\vect(\Xh)$ are indexed by the whole rectilinear grid of multi-indices $i$, $\prod_m n_m$ of them.
(a) In CP the columns of the factors $\mA^{(m)}\in\R^{n_m\times s}$ are the terms: $s$ columns per mode give $R=s$ terms, weighted by $\vLambda\in\R^s$.
(b) In the Facet decomposition the face-splitting product $\fs$ along each row multiplies one column from each facet $\mA^{(m,q)}\in\R^{n_m\times r}$, in every combination $j$: $s=pr$ columns per mode give $R=r^p$ terms, weighted by $\vect(\mLambda)\in\R^{r^p}$.
The matrix in (b) is the grid matrix $\mM$ of~\cref{eq:grid}, and $\vect(\Xh)=\mM\vect(\mLambda)$.}
\label{fig:cp-facet}
\end{figure}

Facet modifies CP by incorporating a free multi-way core over a latent facet axis, allowing the number of rank-one terms to grow exponentially with factor storage.
It keeps CP's form, but further decomposes each factor matrix into $p$ \emph{facets} $\mA^{(m,q)}\in\R^{n_m\times r}$,
indexed by $q\in[p]$ along that axis, independent of the modes.
The factor matrix of mode $m$ is the face-splitting product of its facets, the row-wise Khatri--Rao product~\cite{Slyusar1999} (\cref{fig:cp-facet}).
The index $j$ of CP becomes a multi-index $j=(j_1,\dots,j_p)$, where $j_q\in[r]$ labels a column of facet $q$, so that
\begin{equation}\label{eq:facet}
  \Xh_i = \sum_{j\in[r]^p} \mLambda_j \prod_{m=1}^{d} \prod_{q=1}^{p} \mA^{(m,q)}_{i_m,j_q},
\end{equation}
where the vector $\vLambda$ is replaced by a $p$-way core $\mLambda\in\R^{r\times\cdots\times r}$ that weights each composite rank-one term independently.
This structure gives Facet $s=rp$ columns per mode to obtain $R=r^p$ terms.
In comparison to CP having $R + R n$ parameters in total for a rank-$R$ decomposition,
Facet requires only $R + r \log_r(R)\, n$ total parameters.
For the storage of CP at rank 15, Facet obtains $R=243$ terms with $r=3$, $p=5$, and 228 additional core weights.

The closest prior work is the Hadamard--Hitchcock decomposition (HHD) of Oneto and Vannieuwenhoven~\cite{OnetoVannieuwenhoven2025},
a Hadamard product of CP decompositions motivated by restricted Boltzmann machines~\cite{CuetoMortonSturmfels2010}.
Letting each CP decomposition be indexed by $q\in[p]$, this gives HHD the form
\begin{align*}
  \Xh_i = \prod_{q=1}^{p} \sum_{j_q=1}^{r_q} \lambda^{(q)}_{j_q} \prod_{m=1}^{d} \mA^{(m,q)}_{i_m,j_q}.
\end{align*}
Expanding the product gives~\cref{eq:facet} with facets of widths $r_1,\dots,r_p$ and the core $\mLambda_j=\prod_q\lambda^{(q)}_{j_q}$.
Just as CP gains significant tensor compression by using rank-one terms that let $n$ parameters determine all $N=\prod_m n_m$ entries,
HHD opens a second level of structural compression over rank-one terms, with $s=\sum_q r_q$ stored columns per mode determining $R=\prod_q r_q$ terms, as FedPara~\cite{HyeonWooYeBinOh2022} does for matrices.
With the HHD construction, however, \emph{the core is implicitly restricted to be rank-one}.
No emergent interaction can be switched off without switching off a term it is built from, along with every other interaction that uses that term.
Facet contains HHD at the same factor storage (\cref{rem:hhdbin}), keeping the same second level of compression over latent terms, but it also frees the core to adjust each component independently,
down to zero if needed.

Further, \emph{binary Facet} (BF), the storage-optimal form of Facet, gives every facet width one and an unstored column of ones, which yields the most terms per stored column at every degree (\cref{sec:count}).
HHD's normalization fixes the same column in all of its factors but one, as a gauge fix (\cref{rem:gauge}); BF puts it in every facet.
The column of ones creates \emph{facet skips} that partition the core by \emph{degree}, i.e.~the number of stored columns a term uses.
At $t=1$ BF recovers CP of rank $s$ plus a constant offset, with every interaction off.
For high-order cores, truncating by degree compresses the core by support rather than by rank.
Letting $\Omega_t$ be the subset of core entries of degree $\leq t$,
the core stores $|\Omega_t|=\sum_{k\le t}\binom{s}{k}$ from the full set of $2^s$ weights.
That count depends only on $s$ and $t$, not on the original tensor dimensions,
meaning that the core's share of the storage, $|\Omega_t|/(sn+|\Omega_t|)$, vanishes as the modes grow.
For $s=12$ and $t=3$ it is only 0.4\%--4.8\% on six of the ten tensors of \cref{sec:experiments}.
Notably, at the factor storage of CP of rank $s$, BF contains every rank-$s$ CP, every Facet of any width, and every HHD (\cref{sec:ones,thm:binary,rem:hhdbin}).

Our theory compares models at equal \emph{factor} storage,
and despite the fact that additional core storage is both small and controllable for large tensors,
the question remains whether additional core parameters in BF improve loss beyond an HHD model with additional columns at equal total storage.
The primary hypothesis of this work is that they frequently do when the core's share is small, which is enforceable by truncation degree.

Since BF is the storage-optimal formulation of Facet, it is the model form our experiments compare against other tensor decompositions (\cref{sec:experiments}).
Our experiments include ten real tensors, dense and sparse, under Gaussian, Tweedie, Poisson and Bernoulli losses:
three hyperspectral images, a climate tensor in four- and five-way forms, fluorescence spectra, monthly rainfall, crime counts, and a student chat network in two forms.
Every family is fitted by the same optimizer, with about as many tuning runs as BF, all chosen on validation data, and is judged by its test loss over five seeds.
The first experiment places BF against CP, Tucker, tensor train and HHD on the Pareto frontier of test loss against total storage.
At each point of comparison, we ensure each competitor stores at least as many parameters as BF.
BF sets part of the frontier on nine of the ten tensors,
including most of the range on the three hyperspectral images and five-way ERA5 in the best-fit reading with test losses up to $48\%$ below the next family's.
The second experiment compares BF truncated at several degrees with CP of rank $s$, HHD with $s$ stored columns and Tucker with up to $s$ columns per mode, all at the same factor storage, where BF contains CP and, from degree $p$ on, every HHD with $p$ factors (\cref{sec:ones,rem:hhdbin}).
Since containment is a matter of representable models, not of fitting them, this experiment investigates trainability and what each family's core costs.
On the six tensors fitted with the squared error, BF at $t=3$ beats CP and HHD at every width but one.
However, on the binary and count tensors fitted losses do not always follow containment.
Degrees above six still show a benefit at $s=18$ on the hyperspectral and ERA5 tensors, though the core then holds most of the parameters.

Our hypothesis is tested twice at equal total storage; within the first experiment, this is against HHD in its normalized form, and again by a direct ablation that forces BF's core to be rank one while spending the saved storage on additional facets.
BF's test loss is below the ablation's at $170$ of $212$ matched points and below HHD's at $166$, by margins that broadly grow with the core's parameter share.
The median effect is small only where the core holds under $1\%$ of the parameters.
\paragraph{Additional contributions}\leavevmode
\begin{itemize}[leftmargin=*]
  \item Containment (\cref{sec:binary}): at the same factor storage, BF contains CP of rank $s$ as its degree-one part plus a constant, every Facet of any width, and every HHD, and it holds almost every general form with $p-1$ fewer stored columns per mode (\cref{sec:ones,thm:binary,cor:gaugecost}).
  \item The optimal width (\cref{sec:count}): with every label stored, width three gives the most terms per stored column; exploiting its row gauge, the general model reaches at most $2^{s-1}$ terms; with the ones column, width one gives $2^s$, the most with a full core and at every truncation degree (\cref{prop:radix,prop:gaugewidth,prop:truncated}).
  \item A comparison on ten real tensors against CP, Tucker, tensor train and HHD, with every model tuned on validation and its test loss reported (\cref{sec:experiments}).
\end{itemize}
\Cref{sec:conclusion} discusses these results and the questions that remain;
\cref{app:dimension} gives the evidence for the dimension bound,
and \cref{app:experiments} the experimental details.

\section{The model}
\label{sec:model}

We fix notation, then define the Facet decomposition and read it two ways: as a structured CP and as Hadamard products of CP tensors.

\subsection{Notation}
We follow Kolda and Bader~\cite{KoldaBader2009}, with the multi-index notation of generalized CP~\cite{HongKoldaDuersch2020}, except where stated.
Bold capitals are matrices, bold lower-case letters vectors, and calligraphic letters tensors; an entry, row or column of a matrix or tensor keeps its symbol, as in $\mA_{i,j}$, $\mA_{:,j}$ and $\Xh_i$, while an entry of a vector is plain, as in $\lambda_j$.
A data tensor $\X\in\R^{n_1\times\cdots\times n_d}$ has entries $\X_i$ at multi-indices $i=(i_1,\dots,i_d)$, with $n=\sum_m n_m$ and $N=\prod_m n_m$.
Modes are indexed by $m\in[d]$ and facets by $q\in[p]$, where $[p]=\{1,\dots,p\}$ and $\zset{r}=\{0\}\cup[r]$.
The outer product is $\circ$, the Hadamard (entrywise) product $\had$, the entrywise quotient $\hdiv$, and $\ones$ is the all-ones vector or tensor.
Multi-indices are ordered lexicographically, the last index running fastest, and $\vect$ stacks a tensor in that order; with the column-major order of~\cite{KoldaBader2009}, every iterated product below is taken in the reverse order.

For $\mA\in\R^{I_A\times J}$ and $\mB\in\R^{I_B\times J}$, the Khatri--Rao product $\mA\kr\mB\in\R^{I_AI_B\times J}$ has the entries $[\mA\kr\mB]_{(i_A,i_B),j}=\mA_{i_A,j}\mB_{i_B,j}$,
i.e.~every pair of rows, multiplied entrywise.
For $\mA\in\R^{I\times J_A}$ and $\mB\in\R^{I\times J_B}$, the face-splitting product is its transpose on transposed arguments,
$\mA\fs\mB=(\mA^\top\kr\mB^\top)^\top\in\R^{I\times J_AJ_B}$, with the entries $[\mA\fs\mB]_{i,(j_A,j_B)}=\mA_{i,j_A}\mB_{i,j_B}$,
i.e.~every pair of columns multiplied entrywise~\cite{Slyusar1999}.
Both products are associative, and iterated products are taken left to right.

\subsection{The Facet decomposition}
\begin{definition}[Facet decomposition]\label{def:facet}
In the \emph{general model}, each mode $m\in[d]$ carries $p$ facets $\mA^{(m,q)}\in\R^{n_m\times r_q}$.
Here, $r_1,\dots,r_p\ge1$ are \emph{facet widths} so that each facet indexed by $q\in[p]$ contains $r_q$ stored columns labeled by $j_q\in[r_q]$.
Rank-one terms are formed by multiplying one column from each facet.
A multi-dimensional core tensor $\mLambda\in\R^{r_1\times\cdots\times r_p}$ weights these terms independently as $j$ ranges over $[r_1]\times\cdots\times[r_p]$ in~\cref{eq:facet}.
In the \emph{ones-fixed model}, each facet also has an unstored column~$0$ of ones, $\mA^{(m,q)}_{i,0}=1$,
making the core $\mLambda\in\R^{(r_1+1)\times\cdots\times(r_p+1)}$ with $j$ ranging over $\zset{r_1}\times\cdots\times\zset{r_p}$ in~\cref{eq:facet}.
In both models, the facets store $s=\sum_q r_q$ columns per mode.
The \emph{binary model}, \emph{binary Facet} (BF), is ones-fixed of width one, i.e.~$j_q\in\{0,1\}$ and $p=s$.
\end{definition}

Both models store $sn$ factor parameters, equivalent to the factor storage of CP at rank $s$.
A core may be supported on a subset $\Omega$ of its indices, keeping all others fixed at zero, so that the model contains up to $R=|\Omega|$ rank-one terms.
With a full core, the general model has $R=\prod_q r_q$ terms and the ones-fixed model has $R=\prod_q(r_q+1)$.
The \emph{radix} of each facet (the size of its alphabet over column labels) is $r_q$ in the first case and $r_q+1$ in the second.
CP of rank $s$ is the general model with one facet of width $s$.
With more facets, the same $s$ columns per mode yield more decomposition terms.
We call $R$ the number of terms, not a rank, because $R$ is just an upper bound on the CP rank.
Since $R$ can grow as $2^s$, it may quickly exceed the generic rank of the shape.
Although Facet admits bespoke widths, as with HHD, the counts discussed in \cref{sec:count} favor one width to maximize $R$ subject to $s$.
Thus, we let $r_q=r$ and $s=pr$ going forward unless stated otherwise.
BF contains the general model at the same factor storage and wastes no stored columns on its row gauge (\cref{sec:ones}), so it is the form our experiments test.

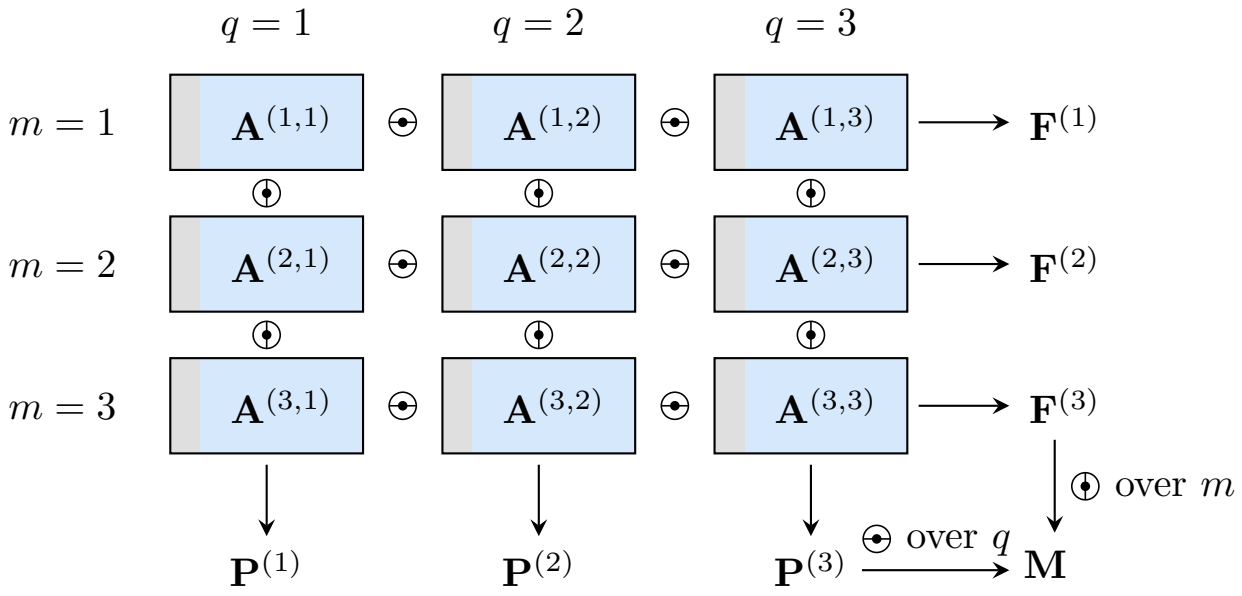
\begin{figure}[t]
\centering
\begin{tikzpicture}[x=1cm,y=1cm,>=stealth,scale=0.75,every node/.style={scale=0.75}]
  \foreach \m in {1,2,3} {
    \foreach \n in {1,2,3} {
      \pgfmathsetmacro{\x}{2.4*\n}
      \pgfmathsetmacro{\y}{-1.25*\m}
      \fill[gray!25] (\x-0.85,\y-0.42) rectangle (\x-0.583,\y+0.42);
      \fill[factorfill] (\x-0.583,\y-0.42) rectangle (\x+0.85,\y+0.42);
      \draw (\x-0.85,\y-0.42) rectangle (\x+0.85,\y+0.42);
      \node at (\x+0.133,\y) {$\mA^{(\m,\n)}$};
    }
    \node at (2.4*1+1.2,-1.25*\m) {$\fs$};
    \node at (2.4*2+1.2,-1.25*\m) {$\fs$};
    \draw[->] (2.4*3+0.95,-1.25*\m) -- (2.4*3+1.75,-1.25*\m);
    \node[anchor=west] at (2.4*3+1.8,-1.25*\m) {$\mF^{(\m)}$};
  }
  \foreach \n in {1,2,3} {
    \node at (2.4*\n,-1.25*1-0.625) {$\kr$};
    \node at (2.4*\n,-1.25*2-0.625) {$\kr$};
    \draw[->] (2.4*\n,-1.25*3-0.52) -- (2.4*\n,-1.25*3-1.15);
    \node[anchor=north] at (2.4*\n,-1.25*3-1.15) {$\mP^{(\n)}$};
  }
  \node[anchor=north west] (M) at (2.4*3+1.75,-1.25*3-1.15) {$\mM$};
  \draw[->] (2.4*3+2.15,-1.25*3-0.3) -- node[right] {$\kr$ over $m$} (2.4*3+2.15,-1.25*3-1.12);
  \draw[->] (2.4*3+0.45,-1.25*3-1.45) -- node[above] {$\fs$ over $q$} (2.4*3+1.75,-1.25*3-1.45);
  \node[anchor=east] at (1.2,-1.25) {$m=1$};
  \node[anchor=east] at (1.2,-2.5) {$m=2$};
  \node[anchor=east] at (1.2,-3.75) {$m=3$};
  \node at (2.4,-0.4) {$q=1$};
  \node at (4.8,-0.4) {$q=2$};
  \node at (7.2,-0.4) {$q=3$};
\end{tikzpicture}
\caption{The grid for $d=3$ modes (rows) and $p=3$ facets (columns). The face-splitting product along row $m$ gives the factor $\mF^{(m)}$ of a CP with $r^p$ terms. The Khatri--Rao product down column $q$ gives $\mP^{(q)}$, whose columns are the vectorized stored terms of facet $q$. Either order gives the grid matrix $\mM$, with $\vect(\Xh)=\mM\vect(\mLambda)$~\cref{eq:grid}. The shaded strip is the implicit column~$0$ of ones of the ones-fixed model, the ``skip'' choice; choosing it in all facets but one gives a CP term.}
\label{fig:grid}
\end{figure}

On a $d\times p$ grid of facets, modes as rows (\cref{fig:grid}), the whole model is one matrix:
\begin{equation}\label{eq:grid}
  \mM \;=\; \BigKr_{m=1}^{d}\Big(\BigFs_{q=1}^{p}\mA^{(m,q)}\Big) \;=\; \BigFs_{q=1}^{p}\Big(\BigKr_{m=1}^{d}\mA^{(m,q)}\Big)
  \quad\text{or}\quad \mM_{i,j}=\prod_{m=1}^{d}\prod_{q=1}^{p} \mA^{(m,q)}_{i_m,\,j_q},
\end{equation}
so that $\vect(\Xh)=\mM\,\vect(\mLambda)$.
By associativity and commutativity of the scalar products in the entrywise expression, both product orders agree.
For two modes and two facets this is the interchange law $(\mA\fs\mB)\kr(\mA'\fs\mB')=(\mA\kr\mA')\fs(\mB\kr\mB')$, and the two orders give two readings of the model.

\paragraph{Horizontal first: a structured CP}
The face-splitting product along row $m$ is the factor matrix $\mF^{(m)}=\mA^{(m,1)}\fs\cdots\fs\mA^{(m,p)}\in\R^{n_m\times r^p}$, so $\vect(\Xh)=(\mF^{(1)}\kr\cdots\kr\mF^{(d)})\vect(\mLambda)$ is a CP with weights $\vect(\mLambda)$ whose factor matrices are constrained to be face-splitting products.

\paragraph{Vertical first: Hadamard products of CP tensors}
The Khatri--Rao product down column $q$ is $\mP^{(q)}=\mA^{(1,q)}\kr\cdots\kr\mA^{(d,q)}\in\R^{N\times r}$,
whose column $l$ is the vectorized \emph{stored term} $\Tc_{q,l}=\mA^{(1,q)}_{:,l}\circ\cdots\circ\mA^{(d,q)}_{:,l}$,
meaning for any weights $\vLambda\in\R^r$ we obtain a vectorized CP tensor of rank $r$ by taking $\mP^{(q)}\vLambda$.
By the mixed-product property~\cite{Slyusar1999}, a face-splitting product applied to a Khatri--Rao product is a Hadamard product: $(\mA\fs\mB)(\mC\kr\mD)=(\mA\mC)\had(\mB\mD)$.
Thus, a rank-one core $\mLambda=\vLambda^{(1)}\circ\cdots\circ\vLambda^{(p)}$ gives $\vect(\Xh)=\mP^{(1)}\vLambda^{(1)}\had\cdots\had\mP^{(p)}\vLambda^{(p)}$.
This is HHD (\cref{sec:hhd}), the Hadamard product of $p$ CP tensors.
Taking a core of CP rank $K$ gives a sum of $K$ such products over the same stored terms.
A free core weights every Hadamard product independently:
\begin{equation}\label{eq:hadamard-form}
  \Xh = \sum_j \mLambda_j\, \Tc_{1,j_1}\had\cdots\had\Tc_{p,j_p}.
\end{equation}

\section{Binary Facet}
\label{sec:ones}

Fixing one column of every facet to ones, i.e.~$\mA^{(m,q)}_{:,0}=\ones$, raises the number of terms at no factor storage.
Because each facet's alphabet of column labels gains the label~$0$, a full core indexes $\prod_q(r_q+1)$ terms while the facets still store $s=\sum_q r_q$ columns per mode.
This modification also removes the row gauge of the general model (\cref{sec:gauge}).
More importantly, each group gains the Hadamard identity $\Tc_{q,0}=\ones$,
which partitions the terms by their multiplicative degree over facets (\cref{sec:degree}) and makes each stored term also a degree-one term of the model.
Moreover, the binary model contains every Facet model at the same factor storage, with or without the ones column (\cref{thm:binary}),
and it is evaluated by degree, at $O(ds+R)$ operations per entry (\cref{sec:computation}).

HHD's normalization (\cref{rem:gauge}) rescales the leading column of every Hadamard factor except the first to ones, so that it need not be stored~\cite{OnetoVannieuwenhoven2025}.
Facet retains the extra ones column to ensure that every stored column can be skipped, including from the first facet.
Combined with a free core, which weights each degree-one term independently and can switch off every higher degree, this lets the model contain CP at degree one.
It also provides an in-model affordance to represent any constant offset with a single degree-zero core parameter at $j=0$.
As a consequence, for any loss and any degree of truncation $t\ge1$, the ones-fixed model fits at least as well as CP of rank $s$ plus a constant in infimum,
although a best approximation need not exist~\cite{deSilvaLim2008}.

\subsection{Gauge freedom}
\label{sec:gauge}

CP's factors can be rescaled column by column, $\hat{\mA}^{(m)}=\mA^{(m)}\diag(\vAlpha^{(m)})$,
provided the weights absorb the composite scale $\hat{\vAlpha}=\BigHad_m\vAlpha^{(m)}$ as $\hat{\vLambda}=\vLambda\hdiv\hat{\vAlpha}$.
This leaves the tensor unchanged along $d$ directions of gauge per term.
Facet inherits similar column scalings with the core absorbing composite scales in each facet index $q$ as $\hat{\vAlpha}^{(q)}=\BigHad_m\vAlpha^{(m,q)}$.
However, the general model also admits additional gauge freedom in row scalings:
\begin{equation}\label{eq:gauge}
  \hat{\mA}^{(m,q)}=\diag(\vBeta^{(m,q)})\,\mA^{(m,q)}\diag(\vAlpha^{(m,q)}),\qquad
  \hat{\mLambda}_j=\mLambda_j\textstyle\prod_q\big(\hat{\alpha}^{(q)}_{j_q}\big)^{-1},
\end{equation}
with $\beta^{(m,q)}_1=1$, so that each row is scaled relative to the first;
this convention avoids a shared degree of freedom between row and column scalings that would otherwise allow both to express the same uniform scaling.
The tensor is unchanged when the row scalings within each mode multiply to one, i.e.~$\prod_q\beta^{(m,q)}_i=1$ for every mode $m$ and row $i$,
since every entry of $\mM$ in~\cref{eq:grid} only gains the column factors canceled by the modified core.
The row scalings have no counterpart in CP since each row meets a single factor.
In contrast, because each composite factor $\BigFs_q\mA^{(m,q)}$ of mode $m$ is a product over the facets,
each row can trade separate scalings with other facets as long as the product remains equal to one (\cref{rem:gauge}).
The general model thus carries $ds$ directions of column gauge and $(p-1)(n-d)$ of row gauge.
The ones column removes the row gauge, since column~$0$ stays ones only if every $\vBeta^{(m,q)}=\ones$,
but the column gauge remains for stored columns $j_q\ge1$, with $\alpha^{(m,q)}_0=1$, whose $d$ directions per stored column are those that the dimension bound of \cref{rem:count} subtracts.
We leave the column gauge free while fitting.
A fit can be read in normal form, with every stored column scaled to unit root mean square and the scales absorbed by the core, as CP's normalized form puts unit columns beside its weights.

\begin{remark}[the row gauge and HHD's normalization]\label{rem:gauge}
In~\cref{eq:hadamard-form},
row scalings can be understood to multiply each group of terms as $\hat{\Tc}_{q,j_q} = \Ec_q\had\Tc_{q,j_q}$ for all $j_q\in[r]$ where $\Ec_q=\vBeta^{(1,q)}\circ\cdots\circ\vBeta^{(d,q)}$.
Requiring the product of row scalings to multiply to one within each mode is equivalent to
the product condition $\Ec_1\had\cdots\had\Ec_p=\ones$ over rank-one scaling tensors.
This is the same Hadamard scaling up to which a Hadamard--Hitchcock decomposition is determined at best~\cite{OnetoVannieuwenhoven2025}.

Take a general model of widths $r_q+1$ and label the columns of each facet $0,\dots,r_q$.
Any consistent permutation between columns within facet $q$ and their corresponding core slices changes nothing.
Likewise, relabeling the order of $q\in[p]$ changes nothing,
so if $p-1$ facets each have a column with no zero entry in any mode,
those columns can be swapped to column~$0$ in facets $2,\dots,p$.
Then, we can select $\vBeta^{(m,q)}$ to set those columns to ones, up to a column scaling that the core absorbs, with facet~$1$ absorbing the product of inverse scalings.
This is the HHD normalization~\cite{OnetoVannieuwenhoven2025},
and the models for which this exact gauge-fix is not possible comprise a set of measure zero.
\end{remark}

\subsection{Degree}
\label{sec:degree}

\begin{definition}[degree]\label{def:degree}
In the ones-fixed model, the support of a term at index $j$ is $\supp(j)=\{q:j_q\neq0\}$, the set of facets that contribute a stored column.
The \emph{degree} is $\deg j=|\supp(j)|$.
For widths $r_1,\dots,r_p$ and truncation degree $t\in\{0,\dots,p\}$,
the model family $\Model_t(r_1,\dots,r_p)$ is the set of ones-fixed Facet decompositions whose core is supported on $\Omega_t=\{j:\deg j\le t\}$.
For binary facets, the support is a subset of stored columns $\supp(j)\subseteq[s]$
and we write the model family simply as $\Bin_t(s)$.
\end{definition}

The ones-fixed model contains the Hadamard identities $\Tc_{q,0}=\ones$,
which serve as a ``skip'' option so that $j_q=0$ means the term skips facet $q$,
and simplify \cref{eq:hadamard-form} to
\begin{equation}\label{eq:graded}
  \Xh = \sum_j \mLambda_j\,\BigHad_{q\in\supp(j)}\Tc_{q,j_q},
\end{equation}
where the empty Hadamard product is $\ones$.
A degree-$k$ index must select $k$ of $p$ distinct facets.
With $r$ stored terms per facet, it follows that truncating at degree $t$ gives $R=|\Omega_t|=\sum_{k\le t}\binom{p}{k}r^k$ terms.
This type of extension with a constant~$1$ before an outer product is a known device to obtain interactions of every order~\cite{ZadehEtAl2017,LiuEtAl2018}.

For binary facets, $j\in\{0,1\}^s$ is just the indicator of the subset $S=\supp(j)$ of stored columns a term uses (\cref{def:degree}).
In the binary model, the form the rest of the paper works in, the core weights are labelled by $S$ directly, indexed by the lattice of subsets of $[s]$:
\begin{equation}\label{eq:binary}
  \Xh = \sum_{S\subseteq[s]} \mLambda_S\,\BigHad_{q\in S}\Tc_q.
\end{equation}
The model is a Hadamard polynomial in its $s$ stored terms, linear in the core, and a term's degree is $|S|$.
Truncating to degree $t$ gives $R=\sum_{k\le t}\binom{s}{k}$ terms.

The degree captures sensitivity to scaling.
Multiplying every stored column of one mode by $\alpha$ scales a term of degree $k$ by $\alpha^k$.
Degree is nevertheless an artifact of how the tensor is parameterized, not a property of the tensor.
Every term is still rank one, so a stored column can equal the Hadamard product of other stored columns.
That is, a term of degree one could reproduce a term of higher degree exactly.

\subsection{Containment}
\label{sec:binary}
We call the $sn$ stored entries of a Facet decomposition its \emph{facet embedding},
the $n\times s$ matrix whose rows track the flattened pairs $(m,i_m)$ for each mode~$m$
and whose columns track the stored columns $(q,j_q)$, $j_q\in[r_q]$, of each facet.
At a fixed facet embedding, the facet width only determines how its columns are grouped into facets.
In the general model of widths $(r_q)_{q=1}^p$, whose family we write as $\Gen(r_1,\dots,r_p)$,
every facet must contribute one stored term to each degree~$p$ composite term.
This is equivalent to a ones-fixed model of the same widths, but with the core only supported on $\{j:j_q\ge1\text{ for every }q\}$.

\begin{theorem}[the binary model contains every width]\label{thm:binary}
Let $r_1,\dots,r_p$ be widths with $\sum_q r_q=s$.
The Facet model families satisfy
\begin{gather*}
  \Gen(r_1,\dots,r_p)\subseteq\Model_p(r_1,\dots,r_p)\subseteq\Bin_p(s),\qquad\text{and}\\
  \Model_t(r_1,\dots,r_p)\subseteq\Bin_t(s),
\end{gather*}
for every truncation degree $t\in\{0,\dots,p\}$.
Each inclusion keeps the facet embedding and core weight of every composite term.
\end{theorem}
\begin{proof}
The three families store $s$ columns per mode, so they can share a fixed facet embedding.
We label its columns by $[s]$ and note that facet~$q$ holds $r_q$ of the labels.
In the ones-fixed model, an index $j$ names the set $S(j)$ of the labels of its columns $(q,j_q)$ with $j_q\ge1$, and its composite term is the degree~$\deg j=|S(j)|$ Hadamard product of the stored terms in $S(j)$.
The binary model weights every subset of $[s]$ independently;
the ones-fixed model weights the subsets that take at most one label from each facet;
and the general model weights subsets with exactly one label per facet.
Therefore, each family's weighted subsets are contained in the next one's,
so a member of one family is a member of the next on the same facet embedding, by keeping the weights of its composite terms and setting the others to zero.
A composite term keeps its degree, so restricting both families to subsets of size at most $t$ keeps the inclusion.
\end{proof}

On a given facet embedding, a width above one or a missing ones column is thus a sparsity pattern on the binary core:
it forbids composite terms that use two columns from the same facet and, without the ones column, those that skip a facet.
At width one, every stored column is its own facet, so the core is indexed by the subsets of $[s]$ and all $s$ columns stand in the same computational relationship to every other stored column.
Larger widths partition the columns into facets whose members never share a term,
which breaks that symmetry and leaves fewer composite terms, but with smaller core storage.

\begin{corollary}[the cost of the row gauge]\label{cor:gaugecost}
Let $r_1,\dots,r_p$ be widths with $\sum_q r_q=s$.
Every member of $\Gen(r_1,\dots,r_p)$ given by a tuple in which all facets but one have a column with no zero entry in any mode,
which holds outside a set of measure zero, lies in $\Bin_{\min\{p,s-p+1\}}(s-p+1)$ with its core on the $\prod_q r_q$ subsets of the general model.
Binary Facet holds it with $p-1$ fewer stored columns per mode than \cref{thm:binary} and the same number of core entries.
\end{corollary}
\begin{proof}
Oneto and Vannieuwenhoven's normalization of HHD~\cite{OnetoVannieuwenhoven2025} transfers to the general facet model.
Relabel so that facet~$1$ is the exception and the zero-free columns are columns~$0$.
The row gauge of \cref{rem:gauge} sets column~$0$ of facets $2,\dots,p$ to ones and leaves $\Xh$ unchanged.
Give facet~$1$ an implicit column of ones that no term uses to obtain a ones-fixed model of widths $r_1,r_2-1,\dots,r_p-1$.
Facets of width zero hold only the ones column and are dropped.
With $s-p+1$ stored columns and the general model's $\prod_q r_q$ terms, each of degree at most $\min\{p,s-p+1\}$, \cref{thm:binary} places it in $\Bin_{\min\{p,s-p+1\}}(s-p+1)$.
\end{proof}

\begin{remark}[HHD]\label{rem:hhdbin}
An HHD is a general model with a rank-one core (\cref{sec:hhd}).
With factor ranks $r_1,\dots,r_p$, it is a member of $\Gen(r_1,\dots,r_p)$, so \cref{thm:binary} holds it in $\Bin_p(s)$ with $s=\sum_q r_q$.
Its normalization is used in the proof of \cref{cor:gaugecost}, showing that a normalized HHD is the ones-fixed model of widths $r_1,r_2-1,\dots,r_p-1$ whose rank-one core vanishes on the slice $j_1=0$.
Thus, binary Facet holds it at its own storage, $s-p+1=r_1+\sum_{q\ge2}(r_q-1)$ columns per mode.
\end{remark}

\subsection{Computation}
\label{sec:computation}

What does the core cost per entry?
By \cref{thm:binary} it suffices to evaluate the binary form, for every width.

\begin{remark}[cost per entry]\label{rem:cost}
In the binary form~\cref{eq:binary}, let the core be supported on a set $\Omega$ of subsets of $[s]$.
We say that $\Omega$ is \emph{weakly hierarchical} when every $S\in\Omega$ with $|S|\ge2$ has a parent $S\setminus\{q\}\in\Omega$ for some $q\in S$.
All downward-closed supports, such as the degree-truncated supports $\Omega_t$, are weakly hierarchical.
With $R=|\Omega|$, one entry $\Xh_i$ costs $O(ds+R)$ operations.
Each of the values $\Tc_q(i)=\prod_m\mA^{(m,q)}_{i_m,1}$ for $q\in[s]$ requires $(d-1)$ multiplications.
Then, iterating through $\Omega$ in order of increasing $|S|$, each monomial $\prod_{q\in S}\Tc_q(i)$ with $|S|\ge2$ can be evaluated by multiplying the parent by one $\Tc_q(i)$.
Finally, the contraction with the core uses $R$ multiply--adds.
\end{remark}

Each term adds at most two operations to CP's $O(ds)$ for every width, and a truncation at degree $t$ bounds the number of terms by $|\Omega_t|$.
Without weak hierarchy an entry costs $O(ds+tR)$.

\section{The optimal width}
\label{sec:count}

We seek the widths for which the general model family and the ones-fixed family maximize the number of terms at fixed column storage.

\begin{proposition}[radix economy]\label{prop:radix}
Without exploiting the row gauge, the general model of shared width $r$ and $p$ facets stores $s=rp$ columns per mode to represent $R=r^p$ composite terms.
Holding $s$ fixed, this gives $R=r^{s/r}=(r^{1/r})^s$ terms,
which is maximized at $r=e$ over the positive reals $r>0$ and at $r=3$ over the integers.
The ones-fixed model with a full core gives $R=(r+1)^{s/r}$ terms, a count that decreases in $r$ over the reals and is therefore largest at $r=1$, where $R=2^s$.
\end{proposition}
\begin{proof}
The derivative of $\ln r/r$ is $(1-\ln r)/r^2$.
It is positive below $e$ and negative above it, so the integer maximum is either $2$ or $3$, and $3^{1/3}\approx1.442$ exceeds $2^{1/2}=4^{1/4}\approx1.414$.
The derivative of $\ln(r+1)/r$ is $h(r)/r^2$ with $h(r)=r/(r+1)-\ln(1+r)$.
Since $h(0)=0$ and $h'(r)=-r/(r+1)^2<0$, $h(r)<0$ for every $r>0$, meaning $\ln(r+1)/r$ decreases and must be largest at $r=1$ over the positive integers.
\end{proof}

The first count is the classical radix economy of number representations~\cite{Hayes2001}, with terms in place of representable numbers.
While this result does not hold after exploiting the row gauge (\cref{prop:gaugewidth}), we still include it in anticipation of future work that may not allow unstored columns in this fashion.
Because the ones column adds a label to each facet's alphabet without adding a stored column, the answer changes.
Further, the result is consistent with an alternative perspective in which the binary model must be maximal because it enables terms from all possible subsets of stored columns.

The row gauge gives the general model part of the same saving.
Outside a set of measure zero, it sets one column of each of $p-1$ facets to ones (\cref{rem:gauge}),
but this is distinct from the ones-fixed case due to the asymmetry of the leading facet.
As a consequence, the widths that maximize the count are then no longer uniform.

\begin{proposition}[the general model with row gauge]\label{prop:gaugewidth}
With its row gauge fixed as in \cref{rem:gauge}, let the general model store $r_1$ columns in facet~$1$ and $r_q$ besides a column of ones in each facet $q\ge2$, with $\sum_q r_q=s$.
Over real widths at fixed $s$ and $p$, its $R=r_1\prod_{q\ge2}(r_q+1)$ terms are the most when $r_1=r_q+1$ for every $q\ge2$.
With $r_q=r$, so that $s=pr+1$, this gives $R=(r+1)^{(s-1)/r}$, which is largest over the positive integers at $r=1$.
Thus, facet~$1$ stores two columns while every other facet only stores one beside an implicit column of ones to obtain $R=2^{s-1}$.
\end{proposition}
\begin{proof}
If we perturb the widths as $r_q=r_q^*+\epsilon\eta_q$, then holding $s$ fixed requires $\sum_q\eta_q=0$.
At $\epsilon=0$,
\[
  \partial_\epsilon R=R^*\Big(\frac{\eta_1}{r_1^*}+\sum_{q\ge2}\frac{\eta_q}{r_q^*+1}\Big),
\]
which only vanishes for every $\eta$ orthogonal to the constant vector if $1/r_1^*=1/(r_q^*+1)$ for every $q\ge2$.
Since $\ln R=\ln r_1+\sum_{q\ge2}\ln(r_q+1)$ is concave and the constraint is linear, this stationary point is the maximum.
Taking $r_1=r+1$ and $r_q=r$, we obtain $R=(r+1)^p$ and $s=pr+1$.
Since $\ln R=(s-1)\ln(r+1)/r$ decreases in $r$ by the proof of \cref{prop:radix}, it is largest at $r=1$.
\end{proof}

This result does not conflict with the binary optimum of \cref{prop:radix} because the gauge only frees one label in $p-1$ facets.
The ones-fixed family is a different model class, and the additional free label in the first facet doubles the term count from $2^{s-1}$ to $2^s$ at the same storage.

Next, we examine optimality of truncated models.
While the gauge-normalized general models admit degree-truncation,
we restrict our attention to the ones-fixed family because it contains all such models at equal storage while placing every facet on equal footing.
Again, the result that follows is consistent with the perspective that the optimum should capture all subsets of stored columns for which the cardinality is fixed.
Thus, truncating the core by degree keeps the optimal width at one. 

\begin{proposition}[the binary width at every degree]\label{prop:truncated}
At $s$ stored columns per mode, the ones-fixed model of width $r$ and $p=s/r$ facets has
\[
  N_k(r)=\binom{p}{k}r^k=\frac{s(s-r)(s-2r)\cdots\big(s-(k-1)r\big)}{k!}
\]
terms of degree $k$, and $N_k(r)\le N_k(1)=\binom{s}{k}$.
For $2\le k\le s$, equality only holds if $r=1$.
So a core truncated at any degree $t$ has $|\Omega_t|=\sum_{k\le t}N_k(r)\le\sum_{k\le t}\binom{s}{k}$ terms, which is maximized at $r=1$.
\end{proposition}
\begin{proof}
A term of degree $k$ chooses $k$ of the $p$ facets and one of the $r$ stored columns of each, which gives the product form.
By the proof of \cref{thm:binary}, each such term names a distinct $k$-subset $S(j)$ of the $s$ stored columns, taking at most one column from each facet, so $N_k(r)\le\binom{s}{k}$.
At $r=1$ every facet holds one column, so every $k$-subset is a term and $N_k(1)=\binom{s}{k}$.
For $r\ge2$ and $2\le k\le s$, some $k$-subset takes two columns of one facet and names no term, so the bound is strict.
Summing over $k\le t$ gives the bound on $|\Omega_t|$.
\end{proof}
\Cref{tab:count} lists the count of non-constant terms at $s=12$, i.e.~$R$ in the general model and $R-1$ in the ones-fixed family.
The general model with a full core and every label stored attains the maximum of $81$ at $r=3$.
With the row gauge exploited (\cref{prop:gaugewidth}), the general model obtains $R=2{,}048$ terms at $r=1$.
CP of rank $12$, with a constant offset, is recovered in the ones-fixed family at $t=1$.
For larger $t$, we see the progression of maxima in the binary family where $r=1$.

\begin{table}[tbp]
\centering
\caption{Example non-constant term counts in facet models using $s=12$ stored columns per mode, the factor storage of CP of rank $12$,
with various widths and corresponding facets.
The first row is the general model with a full core and every label stored,
and the second exploits row gauge so that every facet stores $r$ columns and facets $2,\dots,p$ also have an unstored column of ones.
Subsequent rows show the ones-fixed family with its core truncated at degree $t$.
At $t=1$ every width gives CP of rank $12$, and at $t\ge p$ the core is full.
The ones-fixed counts leave out the constant term $\mLambda_\emptyset\ones$, i.e.~$|\Omega_t|-1$.}
\label{tab:count}
\small
\begin{tabular}{lrrrrrr}
\toprule
width $r$ & 1 & 2 & 3 & 4 & 6 & 12 \\
facets $p=12/r$ & 12 & 6 & 4 & 3 & 2 & 1 \\
\midrule
general, $R=r^p$ & 1 & 64 & \textbf{81} & 64 & 36 & 12 \\
gauge exploited, $R=r(r+1)^{p-1}$ & \textbf{2{,}048} & 486 & 192 & 100 & 42 & 12 \\
ones-fixed, $t=1$ (CP) & 12 & 12 & 12 & 12 & 12 & 12 \\
ones-fixed, $t=2$ & \textbf{78} & 72 & 66 & 60 & 48 & 12 \\
ones-fixed, $t=3$ & \textbf{298} & 232 & 174 & 124 & 48 & 12 \\
ones-fixed, $t=p$ & \textbf{4{,}095} & 728 & 255 & 124 & 48 & 12 \\
\bottomrule
\end{tabular}

\end{table}

\begin{remark}[a count, not expressiveness]\label{rem:count}
The count says how many rank-one terms the model indexes, but this should not be conflated with the set of tensors it represents.
Although the terms are distinct, they are not independent.
No parameterization may reach a set of dimension that exceeds its number of effective parameters,
and CP of rank $s$ has dimension $s(n-d+1)$ when nondefective, so a model with fewer effective parameters cannot contain it, regardless of the term count.
Nor is every stored number effective.
For example, every ones-fixed model admits $sd$ directions of column gauge.
Counting parameters less these directions bounds its dimension by $\min\{N,\,s(n-d)+R\}$, where the support $\Omega$ uses every stored column and $R=|\Omega|$: each core entry adds at most one dimension.
At random parameters, every configuration with $t\ge2$ that we computed attains this bound, including shapes where CP is defective (\cref{app:dimension}).
The comparisons that matter are between sets at equal storage (\cref{thm:binary}) and between their dimensions.
\end{remark}

\section{Relatives}
\label{sec:relatives}

Facet's relatives fall into three groups: models it contains with a constrained core (HHD), polynomial models built from the same products (interaction models), and PARATUCK2, the classical decomposition that multiplies columns within one mode.
Last, CONFAC, PARALIND and block terms also reuse a few columns or a small core, but they combine them linearly or across modes, not by products within a mode.

\paragraph{Hadamard--Hitchcock decompositions}
\label{sec:hhd}
An HHD is the general model with a rank-one core, and binary Facet holds it at its own storage (\cref{rem:hhdbin}).
Oneto and Vannieuwenhoven~\cite{OnetoVannieuwenhoven2025} establish its generic identifiability through the reshaped Kruskal criterion and compute it through the CP decomposition into which it expands.
Their motivation is the restricted Boltzmann machine, whose unnormalized distribution is a rank-one envelope times $\BigHad_q(\ones+\Tc_q)$,
effectively binary Facet with every core entry set to one~\cite{CuetoMortonSturmfels2010}.
They also write every tensor as a Hadamard product of $n_2\cdots n_d$ factors, each the all-ones tensor plus a rank-one term that carries one mode-$1$ fiber~\cite[\S2.2]{OnetoVannieuwenhoven2025}, so HHDs with that many factors reach every tensor, but neither that construction nor the normalized form weights expanded terms independently.

\paragraph{Interaction models}
A core in~\cref{eq:binary} on $\Omega_t$ that depends only on the degree,
i.e.~$\mLambda_S=\gamma_{|S|}$ with scalars $\gamma_k$ for $k\in\zset{t}$, relates Facet to these models.
With $\Tc_q(i)$ being the value of $\Tc_q$ at entry $i$ and $e_k$ the elementary symmetric polynomial of degree $k$, this gives
\[
  \Xh_i=\sum_{k=0}^{t}\gamma_k\,e_k\big(\Tc_1(i),\dots,\Tc_s(i)\big).
\]
Such a core costs $O(ds+st)$ per entry, by the recursion $e_k\gets e_k+\Tc_q(i)\,e_{k-1}$ over $q$, with $k$ running downward.
The polynomials $e_k$ are the ANOVA kernels with which Blondel et al.~\cite{BlondelFujinoUedaIshihata2016} write higher-order factorization machines
that generalize the pairwise interactions of factorization machines~\cite{Rendle2010}.
The key distinction is that they apply these interactions to feature vectors rather than rank-one terms of a tensor decomposition.
Exponential machines~\cite{NovikovTrofimovOseledets2016} weight all $2^s$ products of $s$ features with a core in tensor-train format,
another way to compress Facet's core.
For matrices, FedPara~\cite{HyeonWooYeBinOh2022} writes a weight matrix as $(\mX_1\mY_1^\top)\had(\mX_2\mY_2^\top)$ to obtain up to rank $r^2$ at the storage of rank $2r$.
This form is also used for fine-tuning text-to-image models as LoHa~\cite{Yeh2024} and is studied as the Hadamard decomposition problem~\cite{CiaperoniGionisMannila2024,WertzVandaeleGillis2025,GillisSahaSiciliaVandaele2026}.
These are Facet decompositions with $d=2$, no ones column, and a rank-one core.

\paragraph{PARATUCK2}
Unlike Tucker, whose terms take one column per mode (\cref{sec:intro}), PARATUCK2~\cite{HarshmanLundy1996},~\cite[\S5.5]{KoldaBader2009} multiplies columns within a mode.
Its frontal slices $\mX_{::k}=\mA\,\mD^{A}_k\mH\,\mD^{B}_k\mB^\top$, with $\mD^{A}_k$ and $\mD^{B}_k$ diagonal holding row $k$ of $\mC^{A}$ and $\mC^{B}$, make the factor of the third mode the face-splitting product $\mC^{A}\fs\mC^{B}$.
It is Facet with $d=3$, $p=2$ and core $\mH$, the first facet fixed to ones in mode~$2$ and the second in mode~$1$.

\paragraph{CONFAC, PARALIND and block terms}
CONFAC~\cite{DeAlmeidaFavierMota2008} and PARALIND~\cite{BroHarshmanSidiropoulosLundy2009} make each CP loading a linear combination, often a selection, of a smaller set of columns~\cite{FavierDeAlmeida2014}, which stays in their span, so their multilinear rank is at most the number of stored columns per mode;
Facet's loadings are Hadamard products of stored columns, which leave that span, and its multilinear rank reaches $\min\{n_m,R\}$ in \cref{rem:cprank}.
Block-term decompositions~\cite{DeLathauwer2008} sum blocks of low multilinear rank that combine columns \emph{across modes} through small cores.
Facet's core combines columns \emph{within} each mode.

\section{Experiments}
\label{sec:experiments}

\begin{table}[!b]
\caption{The tensors, with their sources: shape, observed entries $N$ and loss.}
\label{tab:tensors}
\centering\small
\begin{tabular}{llrl}
\toprule
tensor & shape & $N$ & loss \\
\midrule
Amino acids~\cite{Bro1997} & $5\times198\times61$ & $51{,}240$ & squared error \\
Indian Pines~\cite{BaumgardnerBiehlLandgrebe2015} & $145\times145\times200$ & $4.2\times10^{6}$ & squared error \\
Salinas~\cite{GIC_HyperspectralScenes} & $512\times217\times204$ & $2.3\times10^{7}$ & squared error \\
Pavia University~\cite{GIC_HyperspectralScenes} & $610\times340\times103$ & $2.1\times10^{7}$ & squared error \\
ERA5, four-way~\cite{HersbachEtAl2020,RaspEtAl2024} & $1{,}800\times24\times52\times10$ & $2.2\times10^{7}$ & squared error \\
ERA5, five-way~\cite{HersbachEtAl2020,RaspEtAl2024} & $30\times60\times24\times52\times10$ & $2.2\times10^{7}$ & squared error \\
India rainfall~\cite{HongKoldaDuersch2020} & $36\times12\times115$ & $49{,}322$ & Tweedie, $1.5$ \\
UCI by day~\cite{OpsahlPanzarasa2009,HongKoldaDuersch2020} & $200\times200\times195$ & $7.8\times10^{6}$ & Bernoulli \\
UCI, five-way~\cite{OpsahlPanzarasa2009} & $200\times200\times24\times7\times28$ & $1.9\times10^{8}$ & Bernoulli \\
Chicago crime~\cite{FROSTT} & $6{,}186\times24\times77\times32$ & $3.7\times10^{8}$ & Poisson \\
\bottomrule
\end{tabular}

\end{table}

Do the extra terms pay for their storage on real data?
We compare BF with CP, Tucker, TT and HHD on ten real tensors, every family fitted by the same procedure with about the same tuning budget, in two experiments.
In \cref{sec:frontier}, the first set places each family on the frontier of test loss against parameter count and \cref{sec:wins} discusses cases for which BF leads.
In \cref{sec:exp2}, the second set compares each family at equal factor storage, where BF's containment properties hold.
Finally, \cref{sec:hhdexp} provides an ablation that directly examines the effect of constraining the core to be rank one to test the hypothesis of
\cref{sec:intro}.
Methodological details are contained in \cref{app:experiments}.

\subsection{Experimental setup}
\label{sec:setup}

\paragraph{Tensors}
\Cref{tab:tensors} lists the ten tensors and their sources.
We report results on every tensor we ran, including those on which BF does not lead.
\Cref{app:experiments} describes their modes and preprocessing.

\paragraph{Losses and splits}
The loss is squared error on the six real-valued tensors;
Tweedie with power $1.5$ and a log link on rainfall, which takes its zeros and positive amounts in one loss; Poisson with a log link on the crime counts; and Bernoulli with a logit link on the two message tensors~\cite{HongKoldaDuersch2020}.
Ten percent of the observed entries are held out for test, and as many for validation.
For sparse tensors, zero and nonzero entries are held out in equal numbers (\cref{app:experiments}).
The test loss is the mean loss per entry.
For sparse tensors, the means over the zero and the nonzero holdout entries are weighted by their density in the original tensor.

\paragraph{Models and parameter counts}
BF runs at $s\in\{4,6,8,12,18\}$ stored columns per mode with every truncation degree from $2$ to the largest with $t\le6$ and a core no larger than the factors, $|\Omega_t|\le sn$.
We regard $t=1$ as CP of rank $s$ plus a constant (\cref{sec:ones}).
BF's parameter counts set the targets at which the competitors are placed.
At each target, CP takes the rank whose parameter count first reaches BF's.
Tucker and TT search over the rank tuples, and for TT the mode orders, that reach BF's count.
HHD uses the normalized forms of Oneto and Vannieuwenhoven (\cref{rem:gauge}): two factors, the RBM's rank-one envelope and binary factors, and three factors.
Each uses the smallest width that reaches the target count.
Parameters are counted the same way for every family as total stored numbers:
$sn+|\Omega_t|$ for BF;
$s(n+1)+1$ for CP of rank $s$ plus a constant;
$\sum_m n_m\rho_m+\prod_m\rho_m+1$ for Tucker of multilinear rank $(\rho_m)_{m=1}^d$;
the sizes of its cores plus one for TT;
and $sn+s+1$ for HHD with $s$ stored columns.

\paragraph{Model size}
As a study of compressibility, we state BF's parameters as a share of each tensor's $N$ entries.
In the main comparison BF stores at most $0.31\%$ of $N$ on the eight larger tensors, $17\%$ on amino and $8\%$ on rainfall.
In the second experiment, BF at $s=18$ and $t=8$ stores more than twice as many numbers as amino and rainfall have entries; we report these points as they are.

\paragraph{Fitting}
Every family is fitted by Adam~\cite{KingmaBa2015} under a warmup-cosine schedule, and the state with the best validation loss is kept.
Every family trains for the same number of steps on a tensor, set on validation by a pilot that covers every family (\cref{app:experiments}).
Not every run had converged when training stopped.
On the hyperspectral and ERA5 tensors, Tucker and TT had stopped improving, but BF, CP and HHD had not.
Over the last fifth of training, BF's validation loss still fell by a median of $0.7$--$1.9\%$ per tensor and by up to $7.7\%$ for its largest models (\cref{tab:lastfifth}).
The learning rate is at most about a tenth of its peak by then, so longer training would likely help these three families more than Tucker and TT.
On amino BF, Tucker and HHD were still improving, and on the count and binary tensors every family's median gain was under $1\%$.
BF and CP start from random factors or from a CP fitted to the training entries, whichever scores better on validation; Tucker and TT start from their EM fits on the real-valued tensors (\cref{app:experiments}), and HHD from random factors.

\paragraph{Timing}
On one NVIDIA A6000 in single precision with nothing else running, a fused kernel for binary cores of degree at most three took $0.007$--$0.009\,\mu$s per entry for the forward pass at $(s,t)=(18,2)$, with $R=172$ terms, and $0.036$--$0.043\,\mu$s at $(18,3)$, with $R=988$, across the hyperspectral and ERA5 tensors, against $0.007$--$0.010\,\mu$s for CP at matched storage.
That kernel also forms the derivative with respect to the stored terms, at about three times the operations of the evaluation in \cref{rem:cost} at $t=3$, so these times bound that evaluation's from above.
A training step (forward, backward and the Adam update) cost $0.18$--$0.25\,\mu$s per entry at $(18,3)$, against $0.18$--$0.28\,\mu$s for CP and $0.09$--$0.12\,\mu$s for Tucker at matched storage.
Configurations with $t\ge4$ ran on a dense Kronecker-product evaluation, whose times we do not quote.

\paragraph{Tuning and parity}
Every family gets about as many tuning runs as BF on each tensor ($0.67$ to $1.14$ times per tensor, and $0.86$ to $0.96$ times over all ten; \cref{tab:diligence}) and spends them the same way.
For each band of widths $s$, a learning-rate search on three tuning seeds picks a rate on validation by the same rule for every family; that rate holds across the band, and what remains of the budget buys a search over the competitor's candidate structures.
Each kept point is then fitted on five fresh seeds.
Adam was searched over the same grid for every family; on the hyperspectral and ERA5 tensors the EM fits that start Tucker and TT were strong, and Adam rarely improved on them, so most kept Tucker and TT points there are their EM fits ($215$ of $260$ kept TT runs and $285$ of $380$ kept Tucker runs).
The setup was chosen in exploratory runs using validation data from other splits.
Every choice uses validation outcomes, and test results are reported with no subsequent selection.

\paragraph{Matched points}
For a BF point $P$ and a competitor family $f$, the matched point $m_f(P)$ is $f$'s point with the smallest parameter count at or above $P$'s.
A competitor point is placed at the smallest count among its matched BF points, so the competitor matched to $P$ counts against $P$ although it stores slightly more.
$P$ is \emph{on the frontier} when its test loss is below that of every competitor point placed at or below $P$'s count.
We read the test loss in two ways: the best fit (lowest validation loss) of five seeds, and the mean over five seeds.
Since standard practice keeps the validation optimum over many seeds, variance below the mean is a fair asset.

\subsection{The frontier at matched parameter counts}
\label{sec:frontier}

\begin{figure}[p]
\centering
\includegraphics[width=\textwidth]{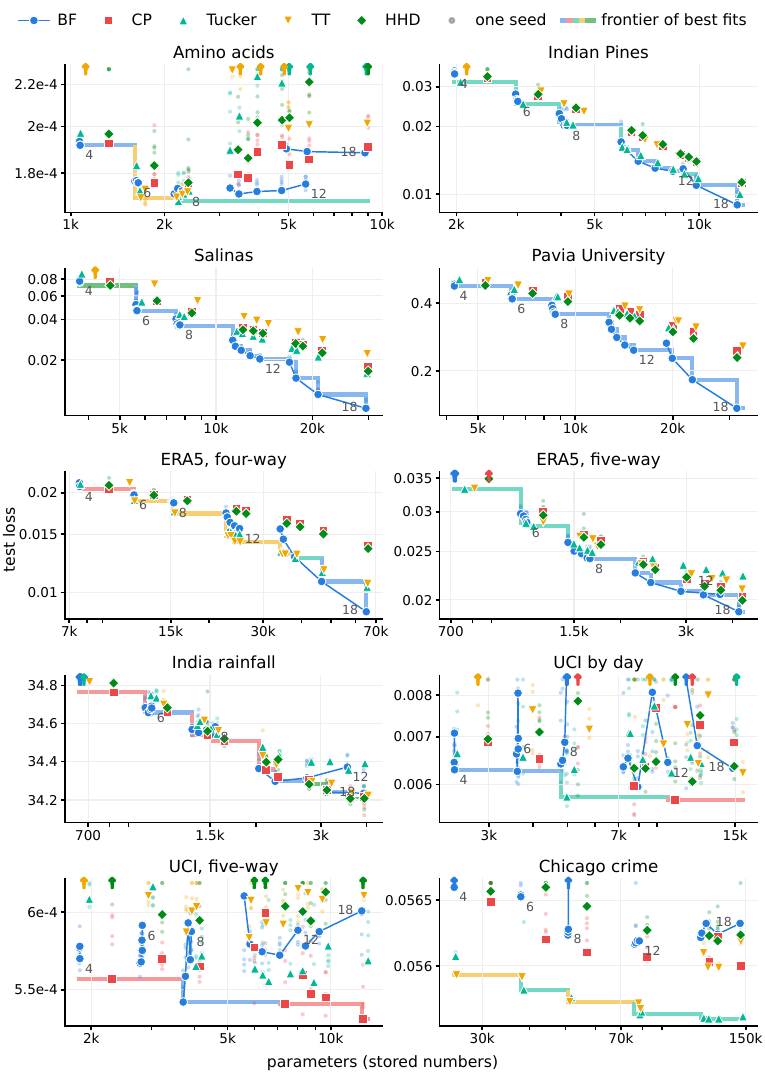}
\caption{Test loss against parameters (stored numbers) for the best fit of every point, the run with the lowest validation loss of five seeds; the faint dots are single seeds, so a seed whose validation loss is higher than the chosen run's can sit below the frontier.
The points of binary Facet (BF) are joined by a line over $t$ for each $s$, which labels the line; the frontier of best fits takes the color of the family that sets each level.
The three-way message tensor holds out $100$ entries for test, as in~\cite{HongKoldaDuersch2020}, so its test losses are noisy.
\Cref{fig:frontiermean} gives the seed means.}
\label{fig:frontier}
\end{figure}

\begin{table}[t]
\caption{Where binary Facet (BF) is Pareto-optimal on each tensor. Best fit: the share of the tensor's range of parameter counts, on a log scale, over which a BF point sets the frontier of \cref{fig:frontier}, every family being read by its best fit, the seed of lowest validation loss. Seed mean: the same share, every family being read by its mean test loss over five seeds. Margin: $1-L_{\mathrm{BF}}/L_{\mathrm{rival}}$ over BF's best fits on the frontier, where the rival is the competitor of lowest test loss placed at or below BF's parameter count. Elsewhere: the families that lead the rest of the range, in order of the share they lead.}
\label{tab:frontier}
\centering\small
\begin{tabular}{lrrll}
\toprule
tensor & best fit & seed mean & margin & elsewhere \\
\midrule
Amino acids & $19\%$ & $19\%$ & $0.4\%$ & Tucker, TT, CP \\
Indian Pines & $55\%$ & $34\%$ & $0.7$--$10.5\%$ & Tucker \\
Salinas & $80\%$ & $80\%$ & $4.9$--$47.7\%$ & HHD \\
Pavia University & $100\%$ & $100\%$ & $0.6$--$40.6\%$ & HHD \\
ERA5, four-way & $16\%$ & $16\%$ & $6.3$--$15.9\%$ & TT, CP, Tucker \\
ERA5, five-way & $58\%$ & $55\%$ & $1.6$--$5.7\%$ & Tucker \\
India rainfall & $34\%$ & $7\%$ & $0.01$--$0.06\%$ & CP, HHD \\
UCI by day & $38\%$ & $38\%$ & $2.9$--$5.2\%$ & Tucker, CP \\
UCI, five-way & $34\%$ & $85\%$ & $2.5\%$ & CP \\
Chicago crime & $0\%$ & $0\%$ & --- & Tucker, TT \\
\bottomrule
\end{tabular}

\end{table}

BF sets part of the frontier on nine of the ten tensors in both readings (\cref{fig:frontier,tab:frontier}), and wherever it does, some BF point stays on it in $96$--$100\%$ of $2{,}000$ bootstrap draws over seeds.
In the best-fit reading it holds most of the range on the three hyperspectral images and five-way ERA5, with test losses up to $48\%$ below the next family's on Salinas and $41\%$ on Pavia University, and the upper end of four-way ERA5, $6$--$16\%$ below Tucker.
It leads narrowly on amino and on the two message tensors, by $0.4$--$5\%$.
On rainfall its margins are at most $0.063\%$ of a loss whose constant part is $32.8$, about $1.5\%$ in deviance, so we count rainfall as a tie.
On the crime counts, TT and Tucker set the whole frontier, and BF's closest point is $0.9\%$ behind.
\Cref{tab:bandsbest,tab:bandsmean} give each family's point in each third of every tensor's range.

\subsection{Where BF leads, and where it does not}
\label{sec:wins}
\label{sec:loses}

On the hyperspectral images, whose modes all have $103$ to $610$ entries, BF holds most of the range in the best-fit reading.
Four-way ERA5 and the crime counts, where it holds least in that reading, each have one long mode, $1{,}800$ cells and $6{,}186$ days, beside short ones.
On the same entries and splits, splitting ERA5's cells into latitude and longitude raises BF's share of the frontier from the upper $16\%$ of the range to the upper $58\%$.
BF's and HHD's test losses vary across seeds, by a median of $0.75\%$ of the mean for BF and $1.4\%$ for HHD, against $0.01\%$ for Tucker and TT.

\subsection{Equal factor storage, and the degree ladder}
\label{sec:exp2}

The second experiment fixes the factor storage at $s\in\{6,12,18\}$ and compares BF at $t\in\{2,3,4,6,8\}$, without the bound $|\Omega_t|\le sn$, with CP of rank $s$, Tucker of ranks $\min(s,n_m)$ and HHD with $s$ stored columns.
BF at $t=3$ has a lower test loss than CP at $22$ of $30$ widths and tensors, and than HHD at $25$ of $30$ (\cref{tab:exp2}); on the six tensors fitted with the squared error it is below both at every width except amino at $s=18$, where CP is lower by $1.9\%$.
Containment speaks of representable sets, and on these tensors fitted losses follow it at every other width.
On the binary and count tensors they do not always: there BF at $t=3$ is above CP at seven of nine widths, by up to $5\%$, and by $23\%$ on the three-way message tensor at $s=18$, whose test holds $100$ entries.
Tucker of ranks $\min(s,n_m)$ is below BF at $12$ of $30$ widths, half of them on the two ERA5 tensors, where its core holds up to $99.7\%$ of its parameters, over a million numbers on five-way ERA5 at $s=18$, and three on the crime counts.

The degree ladder (\cref{tab:ladder}) reads every degree.
At $s=18$, going from $t=6$ to $t=8$ lowers the test loss on the hyperspectral images and the two ERA5 tensors by $8.5$--$38.5\%$ (Indian Pines $8.5\%$, five-way ERA5 $12.1\%$, Salinas $22.9\%$, four-way ERA5 $23.7\%$, Pavia University $38.5\%$), and at $s=12$ by $0.7$--$5.4\%$.
On amino, rainfall, the five-way message tensor and the crime counts it changes the loss by under $1\%$.
On the three-way message tensor, whose test holds $100$ entries, it lowers the loss by $14\%$ at $s=18$ and raises it by $2\%$ at $s=12$.
These cells lie outside the main comparison, whose cores are no larger than their factors: at $s=18$ and $t=8$ the core holds $76$--$97\%$ of the parameters on the hyperspectral and ERA5 tensors.

\subsection{The free core against a rank-one core}
\label{sec:hhdexp}

The hypothesis of \cref{sec:intro} sets BF's free core against a rank-one core with more columns at the same parameter count.
HHD in its authors' normalized forms is one such model, in the main comparison.
The ablation is the cleaner test: BF itself with its core forced to rank one, $\mLambda=\lambda\,\bigcirc_q(1,b_q)$, which changes only how the parameters are split between columns and core.
With $s'$ stored columns it has $s'n+s'+2$ parameters; it is placed at each BF point as a competitor is, at the smallest $s'$ that reaches the point's count, and fitted under BF's protocol, on its splits, seeds and step counts, from its random start only, since a rank-one core admits no CP start.

\begin{figure}[t]
\centering
\includegraphics[width=\textwidth]{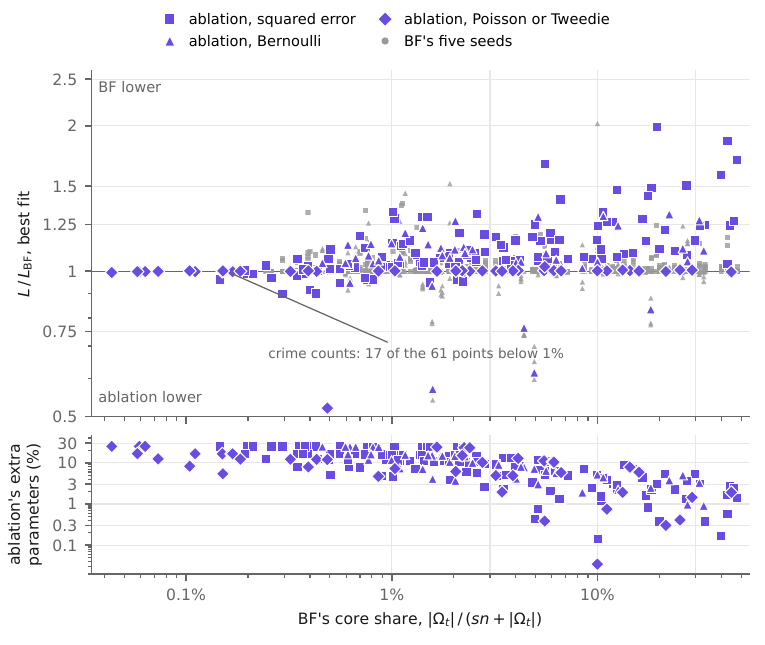}
\caption{Binary Facet (BF) against its rank-one-core ablation at matched parameter counts, one violet marker per BF point of the main comparison, shaped by the tensor's loss. Top: the ablation's best-fit test loss over BF's, $L/L_{\mathrm{BF}}$, against BF's core share $|\Omega_t|/(sn+|\Omega_t|)$; above $1$, BF is lower. Grey markers are BF's own five seeds, $L_{\mathrm{seed}}/L_{\mathrm{BF}}$, which show how much a single run varies. Bottom: how many more parameters the matched ablation point stores than BF.}
\label{fig:ablation}
\end{figure}

BF's test loss is below its matched ablation point's at $170$ of $212$ points in the best-fit reading, and $174$ in seed means, and below its matched HHD point's at $166$ ($176$ in seed means; \cref{fig:ablation}).
\Cref{tab:ablation} in \cref{app:experiments} gives these counts by core share, with HHD alongside.
The margin broadly grows with the core's share, from a median of $0.1\%$ below $1\%$ to $20\%$ from $30\%$ up.
Below $1\%$ the contest is even, and the matched ablation point stores the most extra parameters, $16\%$ at the median against $11\%$ from $1$ to $3\%$ and $6\%$ from $3$ to $10\%$; $17$ of the $23$ points on the crime counts lie there.
From $1\%$ up, BF is below at $137$ of $151$ points, with median margins from $5$ to $20\%$.
The points where the ablation is far lower, on the crime counts and on UCI by day, are cases where validation chose a BF seed whose test loss is far above most of its other seeds.
That selection noise cuts both ways;
comparing median seeds instead would change $4$ of BF's wins to losses and $12$ losses to wins for a total of $178$ wins and $34$ losses.
Every ablation seed is below every BF seed at $15$ points, all with $s=4$ or $6$, where the ablation opens a fifth or seventh column and $16$--$25\%$ more parameters.
Its best-fit loss is lower there by $9$--$10\%$ on Salinas and by $0.6$--$5\%$ on Indian Pines, Pavia University, four-way ERA5 and the crime counts.
The fitted-CP start does not drive BF's wins (\cref{app:experiments}).
At equal factor storage, BF at $t=3$ is below the ablation with $s$ stored columns at $28$ of $30$ widths and tensors,
and at $132$ of $140$ over $t\in\{2,3,4,6,8\}$, while CP of rank $s$ is below it at $20$ of $30$.
The rank-one core ties the ablation's higher-degree terms to its degree-one terms, so they do not help it fit.

\section{Conclusion and open questions}
\label{sec:conclusion}

Facet builds each factor matrix of CP as the face-splitting product of facets and weights every combination of their columns with its own core entry.
With an implicit column of ones, binary Facet (BF) gives the most terms at every degree.
At equal factor storage BF contains
 CP of rank $s$ plus a constant at every degree $t\ge1$ (\cref{sec:ones}),
 every grouping of its columns into wider facets (\cref{thm:binary}),
 almost every general form, with $p-1$ fewer stored columns per mode than that form (\cref{cor:gaugecost}),
 and every normalized HHD on the same columns.
The core's entries do not grow with the tensor's dimensions, so on large tensors these containments cost a small share of the storage.
On ten real tensors, with every family tuned with the same diligence and judged by test loss at matched parameter counts,
 BF sets part of the frontier on nine, over most of the range on the hyperspectral images and five-way ERA5 in the best-fit reading,
 but none on the crime counts where TT and Tucker lead (\cref{sec:experiments}).
At equal factor storage BF at $t=3$ is below CP and HHD at every width but one on the tensors fitted with the squared error,
 and degrees above six still lower the test loss at $s=18$ on the hyperspectral and ERA5 tensors.
Against its own core forced to rank one, with at least as many parameters,
 BF has the lower test loss at $170$ of $212$ points by margins that broadly grow with the core's share.

Two limitations stand out.
We know the model's dimension for $t\ge2$ only numerically, in small cases, and the identifiability of a general core is open.
The experiments use one optimizer, and they stopped while BF, CP and HHD were still improving on the hyperspectral and ERA5 tensors, where most kept Tucker and TT points are their EM fits.
Four questions remain open.

\paragraph{Truncation}
At a fixed total storage, a tradeoff remains between the stored columns $s$ and the truncation degree $t$.
Understanding the limitations of optimizability on high-degree terms would help inform efficient hyperparameter searches
to determine when lower-degree cores with more columns may outperform large cores (\cref{sec:wins}).

\paragraph{Optimization}
BF's and HHD's losses vary across seeds, while those of Tucker and TT, which start from deterministic fits, hardly vary (\cref{sec:wins}).
Would a structured start, another optimizer, or another schedule alter the seed spread, or is it tied to the model parameterization landscape?
Because a stored column can replace a Hadamard product of others (\cref{sec:degree}), a fit can move interactions between the core and the stored columns.
How does this influence the optimization landscape?

\paragraph{Identifiability}
Beyond column scaling and permutations of the stored columns and facets, when is each model generically identifiable?
Is the CP rank of a generic member its number of terms $R$ whenever $R$ is below the generic rank of the shape (\cref{rem:cprank})?
Identifiability would imply that the dimension attains the bound of \cref{rem:count}, as it does in every case we computed with $t\ge2$.
The starting points are the reshaped-Kruskal argument for HHD~\cite{OnetoVannieuwenhoven2025,Kruskal1977,ChiantiniOttavianiVannieuwenhoven2014} and the uniqueness of PARATUCK2~\cite{HarshmanLundy1996,FavierDeAlmeida2014}.

\paragraph{Sparse cores}
Under weak hierarchy every active term costs one multiplication and one multiply--add (\cref{rem:cost}),
meaning appropriate hierarchical penalties~\cite{BienTaylorTibshirani2013} on the core could reduce computation that is not sufficiently beneficial.
Such a penalty must be gauge-invariant, as is the norm $|\mLambda_S|\,\|\BigHad_{q\in S}\Tc_q\|$ of each term.

\section*{Acknowledgments}
The author used Claude (Anthropic), an AI system, in preparing this work, including derivations, numerical checks, code and drafting; the author is responsible for its content.

\appendix
\crefalias{section}{appendix}

\section{The dimension bound and its evidence}
\label{app:dimension}

Let $\varphi$ map the $sn$ stored factor entries and the $R$ core values on $\Omega$ to $\Xh\in\R^N$.
The dimension of the model is that of the image of $\varphi$, a semialgebraic set (a finite union of sets cut out by polynomial equations and inequalities).
It equals the maximal rank of the Jacobian of $\varphi$, which is attained on a dense open set of parameters.

\paragraph{Column scaling}
For a stored column $(q,l)$ and $\alpha\in(\R\setminus\{0\})^d$, multiply $\mA^{(m,q)}_{:,l}$ by $\alpha_m$ for each $m$, and every core entry with $j_q=l$ by $1/\prod_m\alpha_m$.
This leaves $\Xh$ unchanged, because $\Tc_{q,l}$ scales by $\prod_m\alpha_m$ and appears in~\cref{eq:graded} exactly in the terms with $j_q=l$.
At parameters of maximal Jacobian rank with every stored column nonzero, both dense open conditions, the $sd$ directions tangent to these orbits lie in the kernel of the Jacobian.
They are linearly independent, because the factor component of the direction of mode $m$ and column $(q,l)$ is the nonzero column $\mA^{(m,q)}_{:,l}$, in its own block of coordinates.
The Jacobian's rank is therefore at most $sn+R-sd$, and at most $N$, which is the bound of \cref{rem:count}.

\paragraph{Degree one}
At $t=1$, where $R=s+1$, the bound is $s(n-d+1)+1$, the expected dimension of CP of rank $s$ plus one for the constant.
The bound is therefore attained exactly when CP of rank $s$ plus a constant is \emph{nondefective}, that is, when it has this expected dimension, which can fail.
For matrices ($d=2$), CP of rank $s$ has the larger gauge $\mathrm{GL}(s)$, so when $s+1\le\min\{n_1,n_2\}$, $\Model_1$ has dimension $s(n_1+n_2-s)+1$, short of $s(n_1+n_2-1)+1$ by $s(s-1)$.
For $d\ge3$, CP is defective in unbalanced shapes, where one mode is long compared with the product of the others, and in a few exceptional shapes~\cite{AboOttavianiPeterson2009}.
At $8\times2\times2$ with $s=3$, for example, the Jacobian rank is $28$ against the bound $31$ (\cref{tab:defect}).
Degree-two terms remove the defect in every such case we tried.

\begin{table}[tbp]
\centering
\caption{Jacobian rank at random parameters against the dimension bound $\min\{N,\,s(n-d)+R\}$ of \cref{rem:count}, in shapes where CP of rank $s$ is defective, with $s$ binary facets, at $t=1$ (CP plus a constant) and $t=2$.
$^\ast$ marks a bound set by $N$, where $s(n-d)+R$ exceeds it.}
\label{tab:defect}
\small
\begin{tabular}{lrrcc}
\toprule
shape & $s$ & $N$ & $t=1$: rank / bound & $t=2$: rank / bound \\
\midrule
$8\times2\times2$ & 3 & 32 & 28 / 31 & 32 / 32$^\ast$ \\
$16\times2\times2$ & 3 & 64 & 52 / 55 & 58 / 58 \\
$12\times3\times2$ & 4 & 72 & 57 / 61 & 67 / 67 \\
$4\times4\times3$ & 5 & 48 & 45 / 46 & 48 / 48$^\ast$ \\
$3\times3\times2\times2$ & 5 & 36 & 35 / 36 & 36 / 36$^\ast$ \\
$9\times8$ & 3 & 72 & 43 / 49 & 52 / 52 \\
$12\times10$ & 4 & 120 & 73 / 85 & 91 / 91 \\
\bottomrule
\end{tabular}
\end{table}

\paragraph{Evidence}
At random Gaussian parameters we formed the Jacobian of $\varphi$ in double precision and counted its singular values above $10^{-10}$ times the largest.
We did so in $394$ configurations with $t\ge1$, namely every shape $n_1\times n_2\times n_3$ with $6\ge n_1\ge n_2\ge n_3\ge2$, with $s\in\{2,3,4\}$ binary facets and every $t\le s$ ($315$ cases), the CP-defective shapes of \cref{tab:defect}, matrices, and mixed widths up to $(6,1)$ for $d=2,3,4$.
All $273$ configurations with $t\ge2$ attain the bound.
In the $190$ of them where the bound is below $N$, the last retained singular value exceeds the next by at least eleven orders of magnitude.
Of the $121$ configurations with $t=1$, the $19$ below the bound all lie where CP of rank $s$ plus a constant is defective, in unbalanced shapes, in matrices, and at $4\times4\times3$ and $3\times3\times2\times2$ with rank five.
Along the ladder at shape $8\times7\times6$ with $s=4$ binary facets, the Jacobian rank is $77,83,87,88$ for $t=1,\dots,4$, equal to the bound, so the inclusions of the ladder are strict there.
This is evidence at generic points of small cases, not a proof.

\begin{remark}[CP rank above $s$]\label{rem:cprank}
By the horizontal reading of \cref{sec:model}, a member of $\Model_t$ is a CP with $R=|\Omega_t|$ terms, so its CP rank is at most $R$.
At shape $12\times11\times10$ with $s=4$ binary facets, a random member has multilinear rank $(5,5,5)$ at $t=1$, $(11,11,10)$ at $t=2$, and $(12,11,10)$ at $t=4$, that is, $\min\{n_m,R\}$.
Its mode-$1$ unfolding at $t=2$ has rank $11$, and a lower bound on the rank of a matrix holds on a Zariski-open set of parameters, so generic members of $\Bin_2(4)$ at this shape have CP rank at least $11$.
That is exactly their number of terms, $R=|\Omega_2|=11$, although they store only the factors of CP of rank $4$ plus $11$ core entries.
The terms are not only indexed but raise the rank.
\end{remark}

\section{Experimental details}
\label{app:experiments}

This appendix describes the tensors, the training and tuning protocol, and the full results behind \cref{sec:experiments}.

\paragraph{Tensors}
The hyperspectral images are by row, column and spectral band.
Indian Pines and Salinas come from the AVIRIS sensor, with their water-absorption bands removed, and Pavia University from ROSIS.
ERA5's $2$\,m temperature is by cell, hour, day and year, averaged over $6^\circ\times6^\circ$ boxes and read in local solar time, on every seventh day of the year from 2013 to 2022.
The five-way form splits its $1{,}800$ cells into $30$ latitudes by $60$ longitudes, on the same entries.
The amino-acid tensor is by sample, emission and excitation wavelength, with its scatter region masked.
India rainfall is by subdivision, month and year, and the crime counts by day, hour, community area and crime type.
The crime counts are FROSTT's tensor~\cite{FROSTT} in full; its first $482$ days, before May 2002, hold $0.37\%$ of the crimes, because FROSTT dropped reports without a community area.
The message tensors, over the $200$ users who sent the most messages, are by sender, receiver and day, and in the five-way form by sender, receiver, hour, day of the week and week.
Our three-way message tensor has $9{,}594$ nonzeros, against the $9{,}764$ reported in~\cite{HongKoldaDuersch2020}; no tie-break, time zone or day boundary we tried reproduces theirs.
The real-valued tensors keep their raw values, divided by one global scale, the standard deviation of the training entries.

\paragraph{Losses and splits}
The test and validation entries are drawn from fixed seeds as linear indices, so the two ERA5 tensors share them entry for entry.
On the sparse tensors each holdout takes ten percent of the nonzeros and as many zeros, except on the three-way message tensor, where it takes $50$ of each, as in~\cite{HongKoldaDuersch2020}.
Training minibatches there sample nonzeros plus as many zeros~\cite{KoldaHong2020}.
Every run sees the training entries only, and each kept run's test loss was computed once, at the end.

\paragraph{Fitting}
A seed fixes the start and the stream of minibatches for every model, so runs are paired across families.
The learning rate rises linearly over the first $5\%$ of the steps, then decays to zero along a cosine.
The validation loss is checked $40$ times per run, and from the midpoint on a run stops after eight checks in a row without improvement.
A pilot set each tensor's step count (\cref{tab:training}), the same for every family.
On every family's top-ranked structures at two storages, it doubled the steps, at most twice and to at most $48{,}000$, while some pilot configuration still gained $2\%$ or more in validation.
On seven tensors the last doubling still gained that much, by up to $12\%$ for BF on the three-way message tensor and $31\%$ for one HHD form on amino.
\Cref{tab:lastfifth} gives each family's gain over the last fifth of its kept runs.
BF starts either from random columns with $\sigma=0.3$, its degree-one core standard normal and its higher degrees zero, or from a CP of rank $s$ fitted to the training entries, and CP starts in the same two ways at its own rank.
HHD starts from random factors with $\sigma=0.3$.
On the real-valued tensors, Tucker and TT start from their EM fits, which treat every entry outside the training set as missing~\cite{TomasiBro2005}.
Each EM iteration fills those entries with the current fit and takes one HOOI step~\cite{KoldaBader2009}, or a fresh TT-SVD~\cite{Oseledets2011}, on the completed tensor, starting from the tensor with those entries at the training mean; the fit runs at most $30$ iterations and keeps the one of lowest training error.
On the other tensors, Tucker and TT start from HOOI and TT-SVD of a surrogate that holds the training entries in link space and every other entry at the offset.

\begin{table}[!htbp]
\caption{Training settings for each tensor.
A minibatch holds training entries, or nonzeros plus zeros on the sparse tensors, and the step count holds for every family.
The GPU is one NVIDIA A6000.}
\label{tab:training}
\centering\small
\begin{tabular}{lrrl}
\toprule
tensor & minibatch & steps & precision \\
\midrule
Amino acids & $8{,}192$ & $24{,}000$ & double, CPU \\
Indian Pines & $16{,}384$ & $24{,}000$ & single, GPU \\
Salinas & $16{,}384$ & $48{,}000$ & single, GPU \\
Pavia University & $16{,}384$ & $24{,}000$ & single, GPU \\
ERA5, four-way & $16{,}384$ & $12{,}000$ & single, GPU \\
ERA5, five-way & $16{,}384$ & $48{,}000$ & single, GPU \\
India rainfall & $8{,}192$ & $6{,}000$ & double, CPU \\
UCI by day & $1{,}024+1{,}024$ & $24{,}000$ & double, CPU \\
UCI, five-way & $2{,}048+2{,}048$ & $24{,}000$ & single, GPU \\
Chicago crime & $16{,}384+16{,}384$ & $12{,}000$ & single, GPU \\
\bottomrule
\end{tabular}

\end{table}

\begin{table}[!htbp]
\caption{Gain in validation loss over the last fifth of training, in percent, for binary Facet (BF) and each competitor.
A run's gain is the relative drop in its best validation loss from four fifths of its steps to the end, zero if it stopped earlier.
Each cell gives the median / maximum over the family's kept points in the main comparison, each point's gain averaged over its five seeds.}
\label{tab:lastfifth}
\centering\small
\begin{tabular}{lrrrrr}
\toprule
tensor & BF & CP & Tucker & TT & HHD \\
\midrule
Amino acids & $3.8$ / $7.1$ & $0.4$ / $9.8$ & $2.4$ / $5.5$ & $0.0$ / $2.7$ & $1.5$ / $10.4$ \\
Indian Pines & $1.4$ / $7.5$ & $1.1$ / $1.5$ & $0.0$ / $0.2$ & $0.0$ / $0.0$ & $1.6$ / $3.9$ \\
Salinas & $1.3$ / $6.7$ & $1.3$ / $2.3$ & $0.0$ / $1.0$ & $0.0$ / $0.3$ & $0.6$ / $8.2$ \\
Pavia University & $1.9$ / $7.7$ & $0.5$ / $1.0$ & $0.0$ / $0.0$ & $0.0$ / $0.0$ & $1.2$ / $2.9$ \\
ERA5, four-way & $0.7$ / $3.4$ & $1.5$ / $2.9$ & $0.0$ / $0.0$ & $0.0$ / $0.0$ & $1.2$ / $2.1$ \\
ERA5, five-way & $0.9$ / $1.7$ & $0.3$ / $0.4$ & $0.0$ / $0.6$ & $0.1$ / $0.3$ & $1.3$ / $3.2$ \\
India rainfall & $0.0$ / $0.0$ & $0.0$ / $0.0$ & $0.0$ / $0.0$ & $0.0$ / $0.0$ & $0.0$ / $0.0$ \\
UCI by day & $0.3$ / $1.4$ & $0.0$ / $1.0$ & $0.4$ / $2.4$ & $0.1$ / $1.2$ & $0.1$ / $1.1$ \\
UCI, five-way & $0.2$ / $0.5$ & $0.5$ / $1.2$ & $0.1$ / $0.7$ & $0.1$ / $0.6$ & $0.8$ / $1.3$ \\
Chicago crime & $0.0$ / $0.1$ & $0.0$ / $0.1$ & $0.1$ / $0.1$ & $0.1$ / $0.2$ & $0.1$ / $0.1$ \\
\bottomrule
\end{tabular}

\end{table}

\paragraph{Tuning and parity}
For each tensor, family and band $s$, the learning-rate rule runs on three tuning seeds, on BF at $(s,3)$ or on the competitor's top-ranked structure at that point's target.
It tries the rates $10^{-3},3\times10^{-3},\dots,10^{-1}$, extended along the ladder $10^{-5},3\times10^{-5},\dots,1$ while its choice lies at an edge.
A seed \emph{diverges} when its validation loss rises above ten times its start or turns non-finite.
Among the rates at which no seed diverges, the rule keeps the one of lowest \emph{score}, the mean minus the lower semideviation of the seeds' validation losses.
For BF and CP it runs again from the fitted CP start, beginning at the chosen rate and its two ladder neighbors, and the band keeps the start and rate of lower score.
What remains of each competitor's budget buys candidate structures at the band's rate, fitted in rank order while the budget lasts, and each target keeps the candidate of lowest score.
Tucker's candidates are the eight minimal rank tuples reaching the target with the smallest HOSVD truncation error on the training data, and TT's the eight such pairs of mode order and ranks by TT-SVD; on the real-valued tensors both are re-ranked by the training error of their EM fits.
HHD's candidates are its three forms.
Each kept point runs on five fresh report seeds, and one with a diverged report seed reruns them at the next lower rate and keeps the rate of lower score.
\Cref{tab:diligence} counts the runs.

\begin{table}[!htbp]
\caption{Tuning effort over all ten tensors.
Tuning runs are the runs on tuning seeds, and the ratio is to those of binary Facet (BF).
Points are the kept points of the main comparison, and ranked and fitted the mean numbers of candidate structures ranked and fitted per point.
Report runs are the runs on report seeds in both experiments, reruns included.}
\label{tab:diligence}
\centering\small
\begin{tabular}{lrrrrrr}
\toprule
family & tuning runs & ratio & points & ranked & fitted & report runs \\
\midrule
BF & 1,350 & 1.00 & 212 & 1.0 & 1.00 & 1,255 \\
CP & 1,299 & 0.96 & 95 & 1.0 & 1.00 & 615 \\
Tucker & 1,227 & 0.91 & 121 & 8.0 & 2.28 & 760 \\
TT & 1,162 & 0.86 & 107 & 8.0 & 2.21 & 560 \\
HHD & 1,157 & 0.86 & 95 & 3.0 & 3.00 & 620 \\
\bottomrule
\end{tabular}

\end{table}

\begin{figure}[p]
\centering
\includegraphics[width=\textwidth]{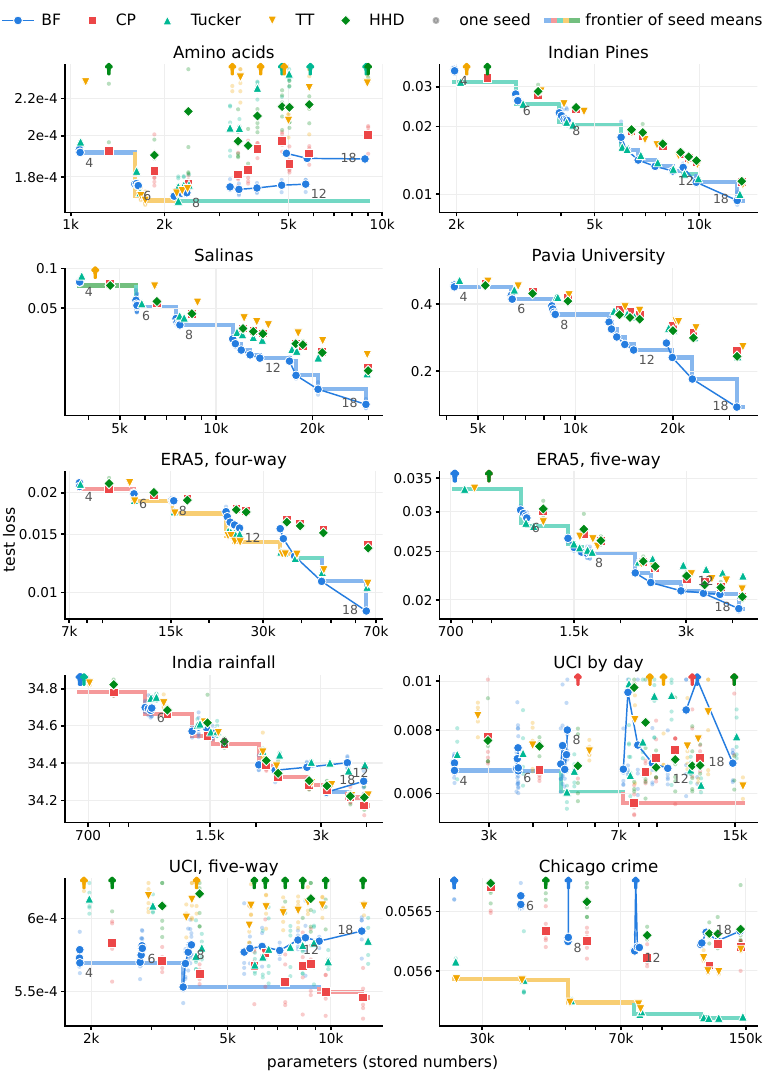}
\caption{\Cref{fig:frontier} with the mean test loss over five seeds in place of the best fit.}
\label{fig:frontiermean}
\end{figure}

\paragraph{Results across the range}
\Cref{tab:bandsbest,tab:bandsmean} give every family's point in each third of every tensor's range, and \cref{fig:frontiermean} repeats \cref{fig:frontier} in seed means.
Two BF runs on the crime counts have test losses far above their validation losses, one at $10^{10}$ and one at about twice its point's median; we keep them.
They raise the seed means of their points, and the second is also its point's best fit, chosen on validation.

\begin{table}[!htbp]
\caption{Best-fit test loss in each third of the range.
Each tensor's range of binary Facet (BF) parameter counts is cut into thirds on a log scale, given in the range column, and a competitor point falls in the third of the count at which it is placed (\cref{sec:setup}).
Each cell is the family's point in that third of lowest validation score, the mean minus the lower semideviation of its seeds' validation losses, read by its best fit.
A family's point can lie anywhere in its third; \cref{fig:frontier} compares the families at matched parameter counts.
Each loss is printed as a multiple of the tensor's scale.
Bold marks the lowest loss in the row, and $^\dagger$ a point with a diverged report seed, kept as it is.}
\label{tab:bandsbest}
\centering\setlength{\tabcolsep}{4pt}\resizebox{\textwidth}{!}{\begin{tabular}{lllrrrrr}
\toprule
tensor & scale & range & BF & CP & Tucker & TT & HHD \\
\midrule
Amino acids & $10^{-4}$ & 1,067--2,156 & $1.718$ & $1.751$ & $\mathbf{1.709}$ & $1.734$ & $1.832$ \\
 &  & 2,156--4,356 & $1.739$ & $1.796$ & $\mathbf{1.69}$ & $1.725$ & $1.898$ \\
 &  & 4,356--8,800 & $\mathbf{1.731}$ & $1.835$ & $2.497$ & $1.991$ & $2.04$ \\
\midrule
Indian Pines & $10^{-2}$ & 1,971--3,684 & $2.582$ & $2.742$ & $\mathbf{2.519}$ & $2.862$ & $2.777$ \\
 &  & 3,684--6,885 & $\mathbf{1.401}$ & $1.799$ & $1.49$ & $1.746$ & $1.824$ \\
 &  & 6,885--12,868 & $\mathbf{0.8972}$ & $1.125$ & $1.002$ & $1.102$ & $1.131$ \\
\midrule
Salinas & $10^{-2}$ & 3,743--7,441 & $\mathbf{4.641}$ & $5.469$ & $5.437$ & $7.332$ & $5.527$ \\
 &  & 7,441--14,793 & $\mathbf{2.032}$ & $3.2$ & $2.876$ & $3.718$ & $3.154$ \\
 &  & 14,793--29,410 & $\mathbf{0.871}$ & $1.773$ & $1.601$ & $2.217$ & $1.646$ \\
\midrule
Pavia University & $10^{-1}$ & 4,223--8,257 & $\mathbf{4.181}$ & $4.552$ & $4.626$ & $4.803$ & $4.424$ \\
 &  & 8,257--16,146 & $\mathbf{2.473}$ & $3.569$ & $3.519$ & $3.734$ & $3.338$ \\
 &  & 16,146--31,570 & $\mathbf{1.363}$ & $2.454$ & $2.329$ & $2.57$ & $2.294$ \\
\midrule
ERA5, four-way & $10^{-2}$ & 7,555--15,491 & $1.864$ & $1.903$ & $1.757$ & $\mathbf{1.732}$ & $1.892$ \\
 &  & 15,491--31,763 & $1.56$ & $1.766$ & $1.502$ & $\mathbf{1.42}$ & $1.73$ \\
 &  & 31,763--65,128 & $\mathbf{0.8753}$ & $1.386$ & $1.041$ & $1.064$ & $1.357$ \\
\midrule
ERA5, five-way & $10^{-2}$ & 715--1,286 & $2.858$ & $3.001$ & $\mathbf{2.808}$ & $2.861$ & $2.953$ \\
 &  & 1,286--2,311 & $\mathbf{2.265}$ & $2.379$ & $2.385$ & $2.359$ & $2.353$ \\
 &  & 2,311--4,156 & $\mathbf{1.895}$ & $2.026$ & $2.237$ & $2.1$ & $1.996$ \\
\midrule
India rainfall & $1$ & 663--1,199 & $34.67$ & $\mathbf{34.66}$ & $34.73$ & $34.7$ & $34.68$ \\
 &  & 1,199--2,169 & $34.363$ & $\mathbf{34.358}$ & $34.477$ & $34.43$ & $34.397$ \\
 &  & 2,169--3,922 & $34.235$ & $34.214$ & $34.391$ & $34.223$ & $\mathbf{34.208}$ \\
\midrule
UCI by day & $10^{-2}$ & 2,391--4,386 & $0.6729$ & $\mathbf{0.651}$ & $0.656$ & $0.7625$ & $0.6947$ \\
 &  & 4,386--8,045 & $0.6352$ & $\mathbf{0.5973}$ & $0.6509$ & $0.6282$ & $0.6319$ \\
 &  & 8,045--14,758 & $1.212$ & $\mathbf{0.5716}$ & $0.774$ & $0.6223$$^\dagger$ & $0.6057$ \\
\midrule
UCI, five-way & $10^{-4}$ & 1,847--3,476 & $5.696$ & $\mathbf{5.693}$ & $6.176$ & $6.111$ & $5.984$ \\
 &  & 3,476--6,541 & $\mathbf{5.425}$ & $5.646$ & $5.593$ & $5.829$ & $5.945$ \\
 &  & 6,541--12,310 & $5.777$ & $\mathbf{5.453}$ & $5.553$ & $6.16$ & $5.942$ \\
\midrule
Chicago crime & $10^{-2}$ & 25,287--45,253 & $5.653$ & $5.62$ & $\mathbf{5.582}$ & $5.591$ & $5.657$ \\
 &  & 45,253--80,982 & $5.616$ & $5.607$ & $\mathbf{5.563}$ & $5.567$ & $5.627$ \\
 &  & 80,982--144,922 & $5.622$ & $5.603$ & $\mathbf{5.56}$ & $5.599$ & $5.619$ \\
\bottomrule
\end{tabular}
}
\end{table}

\begin{sidewaystable}
\caption{Seed mean in each third of the range.
The points of \cref{tab:bandsbest}, read by the mean $\pm$ standard deviation of the test loss over five seeds, as multiples of the tensor's scale, with the lowest mean in bold.}
\label{tab:bandsmean}
\centering\setlength{\tabcolsep}{4pt}\begin{tabular}{lllrrrrr}
\toprule
tensor & scale & range & BF & CP & Tucker & TT & HHD \\
\midrule
Amino acids & $10^{-4}$ & 1,067--2,156 & $1.713$\,$\pm$\,$0.0026$ & $1.769$\,$\pm$\,$0.026$ & $1.757$\,$\pm$\,$0.043$ & $\mathbf{1.695}$\,$\pm$\,$0.023$ & $1.903$\,$\pm$\,$0.054$ \\
 &  & 2,156--4,356 & $1.74$\,$\pm$\,$0.0029$ & $1.811$\,$\pm$\,$0.06$ & $\mathbf{1.693}$\,$\pm$\,$0.002$ & $1.746$\,$\pm$\,$0.019$ & $1.972$\,$\pm$\,$0.11$ \\
 &  & 4,356--8,800 & $\mathbf{1.762}$\,$\pm$\,$0.021$ & $1.862$\,$\pm$\,$0.052$ & $2.344$\,$\pm$\,$0.089$ & $2.079$\,$\pm$\,$0.051$ & $2.151$\,$\pm$\,$0.12$ \\
\midrule
Indian Pines & $10^{-2}$ & 1,971--3,684 & $2.601$\,$\pm$\,$0.022$ & $2.742$\,$\pm$\,$0.00096$ & $\mathbf{2.519}$\,$\pm$\,$0.00013$ & $2.862$\,$\pm$\,$0$ & $2.86$\,$\pm$\,$0.11$ \\
 &  & 3,684--6,885 & $\mathbf{1.418}$\,$\pm$\,$0.013$ & $1.806$\,$\pm$\,$0.0047$ & $1.49$\,$\pm$\,$0$ & $1.746$\,$\pm$\,$0$ & $1.88$\,$\pm$\,$0.096$ \\
 &  & 6,885--12,868 & $\mathbf{0.938}$\,$\pm$\,$0.048$ & $1.133$\,$\pm$\,$0.0059$ & $1.002$\,$\pm$\,$0$ & $1.102$\,$\pm$\,$0$ & $1.142$\,$\pm$\,$0.0098$ \\
\midrule
Salinas & $10^{-2}$ & 3,743--7,441 & $\mathbf{5.136}$\,$\pm$\,$0.65$ & $5.469$\,$\pm$\,$0.00029$ & $5.437$\,$\pm$\,$0.00023$ & $7.332$\,$\pm$\,$0$ & $5.625$\,$\pm$\,$0.11$ \\
 &  & 7,441--14,793 & $\mathbf{2.09}$\,$\pm$\,$0.07$ & $3.211$\,$\pm$\,$0.0085$ & $2.876$\,$\pm$\,$0$ & $3.718$\,$\pm$\,$0$ & $3.198$\,$\pm$\,$0.04$ \\
 &  & 14,793--29,410 & $\mathbf{0.9323}$\,$\pm$\,$0.068$ & $1.781$\,$\pm$\,$0.0073$ & $1.601$\,$\pm$\,$0$ & $2.217$\,$\pm$\,$0$ & $1.68$\,$\pm$\,$0.025$ \\
\midrule
Pavia University & $10^{-1}$ & 4,223--8,257 & $\mathbf{4.199}$\,$\pm$\,$0.014$ & $4.556$\,$\pm$\,$0.0049$ & $4.638$\,$\pm$\,$0.011$ & $4.803$\,$\pm$\,$0$ & $4.456$\,$\pm$\,$0.034$ \\
 &  & 8,257--16,146 & $\mathbf{2.487}$\,$\pm$\,$0.011$ & $3.576$\,$\pm$\,$0.0069$ & $3.519$\,$\pm$\,$0$ & $3.734$\,$\pm$\,$0$ & $3.419$\,$\pm$\,$0.054$ \\
 &  & 16,146--31,570 & $\mathbf{1.38}$\,$\pm$\,$0.013$ & $2.459$\,$\pm$\,$0.0043$ & $2.329$\,$\pm$\,$0$ & $2.57$\,$\pm$\,$0$ & $2.331$\,$\pm$\,$0.037$ \\
\midrule
ERA5, four-way & $10^{-2}$ & 7,555--15,491 & $1.892$\,$\pm$\,$0.024$ & $1.912$\,$\pm$\,$0.0074$ & $1.757$\,$\pm$\,$0$ & $\mathbf{1.732}$\,$\pm$\,$0$ & $1.899$\,$\pm$\,$0.0089$ \\
 &  & 15,491--31,763 & $1.565$\,$\pm$\,$0.0045$ & $1.766$\,$\pm$\,$0$ & $1.502$\,$\pm$\,$0$ & $\mathbf{1.42}$\,$\pm$\,$0$ & $1.75$\,$\pm$\,$0.02$ \\
 &  & 31,763--65,128 & $\mathbf{0.8797}$\,$\pm$\,$0.0076$ & $1.39$\,$\pm$\,$0.0037$ & $1.041$\,$\pm$\,$0$ & $1.064$\,$\pm$\,$0$ & $1.361$\,$\pm$\,$0.0029$ \\
\midrule
ERA5, five-way & $10^{-2}$ & 715--1,286 & $2.917$\,$\pm$\,$0.056$ & $3.014$\,$\pm$\,$0.023$ & $\mathbf{2.808}$\,$\pm$\,$0$ & $2.861$\,$\pm$\,$0.0001$ & $3.041$\,$\pm$\,$0.079$ \\
 &  & 1,286--2,311 & $\mathbf{2.265}$\,$\pm$\,$0.0003$ & $2.381$\,$\pm$\,$0.0018$ & $2.385$\,$\pm$\,$0$ & $2.359$\,$\pm$\,$2.7\times10^{-5}$ & $2.39$\,$\pm$\,$0.037$ \\
 &  & 2,311--4,156 & $\mathbf{1.922}$\,$\pm$\,$0.021$ & $2.032$\,$\pm$\,$0.0094$ & $2.237$\,$\pm$\,$0$ & $2.1$\,$\pm$\,$0.00017$ & $2.03$\,$\pm$\,$0.021$ \\
\midrule
India rainfall & $1$ & 663--1,199 & $34.684$\,$\pm$\,$0.046$ & $\mathbf{34.662}$\,$\pm$\,$0.0019$ & $34.756$\,$\pm$\,$0.018$ & $34.722$\,$\pm$\,$0.028$ & $34.685$\,$\pm$\,$0.012$ \\
 &  & 1,199--2,169 & $34.39$\,$\pm$\,$0.034$ & $\mathbf{34.389}$\,$\pm$\,$0.027$ & $34.464$\,$\pm$\,$0.014$ & $34.458$\,$\pm$\,$0.059$ & $34.413$\,$\pm$\,$0.019$ \\
 &  & 2,169--3,922 & $34.3$\,$\pm$\,$0.061$ & $\mathbf{34.17}$\,$\pm$\,$0.034$ & $34.39$\,$\pm$\,$0.00092$ & $34.23$\,$\pm$\,$0.003$ & $34.22$\,$\pm$\,$0.045$ \\
\midrule
UCI by day & $10^{-3}$ & 2,391--4,386 & $\mathbf{6.651}$\,$\pm$\,$0.57$ & $6.67$\,$\pm$\,$0.44$ & $7.204$\,$\pm$\,$1$ & $7.464$\,$\pm$\,$0.76$ & $7.63$\,$\pm$\,$0.95$ \\
 &  & 4,386--8,045 & $6.699$\,$\pm$\,$0.77$ & $\mathbf{5.745}$\,$\pm$\,$0.35$ & $7.588$\,$\pm$\,$1.7$ & $8.386$\,$\pm$\,$1.5$ & $8.286$\,$\pm$\,$4.1$ \\
 &  & 8,045--14,758 & $8.769$\,$\pm$\,$3.2$ & $7.306$\,$\pm$\,$0.89$ & $9.349$\,$\pm$\,$1.9$ & $\mathbf{6.198}$\,$\pm$\,$0.22$$^\dagger$ & $6.804$\,$\pm$\,$0.89$ \\
\midrule
UCI, five-way & $10^{-4}$ & 1,847--3,476 & $\mathbf{5.691}$\,$\pm$\,$0.039$ & $5.702$\,$\pm$\,$0.067$ & $6.094$\,$\pm$\,$0.053$ & $6.165$\,$\pm$\,$0.14$ & $6.091$\,$\pm$\,$0.23$ \\
 &  & 3,476--6,541 & $\mathbf{5.53}$\,$\pm$\,$0.074$ & $5.616$\,$\pm$\,$0.052$ & $5.733$\,$\pm$\,$0.13$ & $5.95$\,$\pm$\,$0.13$ & $6.18$\,$\pm$\,$0.34$ \\
 &  & 6,541--12,310 & $5.864$\,$\pm$\,$0.19$ & $\mathbf{5.498}$\,$\pm$\,$0.11$ & $5.786$\,$\pm$\,$0.24$ & $6.057$\,$\pm$\,$0.098$ & $6.144$\,$\pm$\,$0.26$ \\
\midrule
Chicago crime & $10^{-2}$ & 25,287--45,253 & $5.654$\,$\pm$\,$0.00092$ & $5.633$\,$\pm$\,$0.014$ & $5.593$\,$\pm$\,$0.023$ & $\mathbf{5.592}$\,$\pm$\,$0.00045$ & $5.674$\,$\pm$\,$0.016$ \\
 &  & 45,253--80,982 & $5.617$\,$\pm$\,$0.00079$ & $5.611$\,$\pm$\,$0.0074$ & $\mathbf{5.564}$\,$\pm$\,$0.00038$ & $5.568$\,$\pm$\,$0.00051$ & $5.63$\,$\pm$\,$0.0044$ \\
 &  & 80,982--144,922 & $5.622$\,$\pm$\,$0.00085$ & $5.604$\,$\pm$\,$0.0014$ & $\mathbf{5.561}$\,$\pm$\,$0.00034$ & $5.599$\,$\pm$\,$0.0017$ & $5.631$\,$\pm$\,$0.0095$ \\
\bottomrule
\end{tabular}

\end{sidewaystable}

\paragraph{Equal factor storage}
\Cref{tab:exp2} gives the second experiment's best fits at $t=3$, and \cref{tab:ladder} BF's at every degree.

\begin{table}[!htbp]
\caption{Equal factor storage.
Best-fit test loss of binary Facet (BF) at $t=3$, CP of rank $s$, HHD with $s$ stored columns and Tucker of ranks $\min(s,n_m)$, at $s$ stored columns per mode, and the share of Tucker's parameters held by its core.
Each loss is printed as a multiple of the tensor's scale.
Bold marks the lowest loss in the row; where Tucker's core holds most of its parameters, Tucker stores far more numbers than the other families.}
\label{tab:exp2}
\centering\setlength{\tabcolsep}{4pt}\begin{tabular}{llrrrrrr}
\toprule
tensor & scale & $s$ & BF, $t=3$ & CP & HHD & Tucker & Tucker's core \\
\midrule
Amino acids & $10^{-4}$ & 6 & $1.77$ & $1.846$ & $1.997$ & $\mathbf{1.688}$ & $10.3\%$ \\
 &  & 12 & $\mathbf{1.718}$ & $1.747$ & $1.912$ & $2.171$ & $18.7\%$ \\
 &  & 18 & $1.89$ & $\mathbf{1.855}$ & $1.972$ & $2.579$ & $25.7\%$ \\
\addlinespace
Indian Pines & $10^{-2}$ & 6 & $\mathbf{2.631}$ & $2.978$ & $3.045$ & $2.902$ & $6.9\%$ \\
 &  & 12 & $\mathbf{1.567}$ & $1.994$ & $2.022$ & $1.894$ & $22.7\%$ \\
 &  & 18 & $\mathbf{1.096}$ & $1.496$ & $1.517$ & $1.36$ & $39.8\%$ \\
\addlinespace
Salinas & $10^{-2}$ & 6 & $\mathbf{4.741}$ & $6.445$ & $6.526$ & $6.24$ & $3.7\%$ \\
 &  & 12 & $\mathbf{2.53}$ & $3.686$ & $3.541$ & $3.563$ & $13.4\%$ \\
 &  & 18 & $\mathbf{1.462}$ & $2.797$ & $2.74$ & $2.652$ & $25.8\%$ \\
\addlinespace
Pavia University & $10^{-1}$ & 6 & $\mathbf{4.197}$ & $4.708$ & $4.594$ & $4.692$ & $3.3\%$ \\
 &  & 12 & $\mathbf{3.064}$ & $3.89$ & $3.67$ & $3.834$ & $12.0\%$ \\
 &  & 18 & $\mathbf{2.275}$ & $3.279$ & $3.048$ & $3.201$ & $23.5\%$ \\
\addlinespace
ERA5, four-way & $10^{-2}$ & 6 & $1.974$ & $2.012$ & $2.018$ & $\mathbf{1.96}$ & $10.3\%$ \\
 &  & 12 & $1.69$ & $1.816$ & $1.791$ & $\mathbf{1.627}$ & $43.3\%$ \\
 &  & 18 & $1.449$ & $1.669$ & $1.644$ & $\mathbf{1.406}$ & $63.3\%$ \\
\addlinespace
ERA5, five-way & $10^{-2}$ & 6 & $2.942$ & $3.236$ & $3.141$ & $\mathbf{2.918}$ & $88.0\%$ \\
 &  & 12 & $2.167$ & $2.434$ & $2.383$ & $\mathbf{1.753}$ & $99.0\%$ \\
 &  & 18 & $1.895$ & $2.18$ & $2.161$ & $\mathbf{1.337}$ & $99.7\%$ \\
\addlinespace
India rainfall & $1$ & 6 & $\mathbf{34.66}$ & $34.72$ & $34.74$ & $34.68$ & $18.2\%$ \\
 &  & 12 & $\mathbf{34.3}$ & $34.39$ & $34.42$ & $34.4$ & $46.9\%$ \\
 &  & 18 & $34.24$ & $34.25$ & $\mathbf{34.23}$ & $34.32$ & $57.6\%$ \\
\addlinespace
UCI by day & $10^{-3}$ & 6 & $\mathbf{6.259}$ & $6.458$ & $7.789$ & $9.691$ & $5.7\%$ \\
 &  & 12 & $6.532$ & $6.742$ & $6.166$ & $\mathbf{6.021}$ & $19.5\%$ \\
 &  & 18 & $6.803$ & $\mathbf{5.548}$ & $6.488$ & $7.552$ & $35.3\%$ \\
\addlinespace
UCI, five-way & $10^{-4}$ & 6 & $5.675$ & $5.636$ & $6.251$ & $\mathbf{5.416}$ & $73.8\%$ \\
 &  & 12 & $5.789$ & $\mathbf{5.525}$ & $6.013$ & $6.631$ & $96.4\%$ \\
 &  & 18 & $5.871$ & $\mathbf{5.593}$ & $6.004$ & $7.722$ & $98.9\%$ \\
\addlinespace
Chicago crime & $10^{-2}$ & 6 & $5.653$ & $5.63$ & $5.65$ & $\mathbf{5.609}$ & $3.3\%$ \\
 &  & 12 & $5.616$ & $5.606$ & $5.626$ & $\mathbf{5.571}$ & $21.5\%$ \\
 &  & 18 & $5.625$ & $5.605$ & $5.617$ & $\mathbf{5.564}$ & $48.0\%$ \\
\bottomrule
\end{tabular}

\end{table}

\begin{table}[!htbp]
\caption{The degree ladder.
Best-fit test loss of binary Facet (BF) at $s\in\{6,12,18\}$ and every degree run, $t=1$ being CP of rank $s$.
The column $t=5$ comes from the main comparison, which runs it where $|\Omega_5|\le sn$.
Each loss is printed as a multiple of the tensor's scale, and blank cells were not run.
Bold marks the lowest loss in the row, the best degree at that width, and an underline the lowest on the tensor at any width and degree; values that print alike share the mark.}
\label{tab:ladder}
\centering\setlength{\tabcolsep}{4pt}\resizebox{\textwidth}{!}{\begin{tabular}{llrrrrrrrr}
\toprule
tensor & scale & $s$ & $t=1$ & $t=2$ & $t=3$ & $t=4$ & $t=5$ & $t=6$ & $t=8$ \\
\midrule
Amino acids & $10^{-4}$ & 6 & $1.846$ & $1.768$ & $1.77$ & $1.762$ & $\mathbf{1.761}$ & $\mathbf{1.761}$ &  \\
 &  & 12 & $1.747$ & $1.741$ & $\underline{\mathbf{1.718}}$ & $1.727$ & $1.731$ & $1.756$ & $1.757$ \\
 &  & 18 & $\mathbf{1.855}$ & $1.902$ & $1.89$ & $1.885$ &  & $1.886$ & $1.885$ \\
\addlinespace
Indian Pines & $10^{-2}$ & 6 & $2.978$ & $2.782$ & $2.631$ & $2.595$ & $2.603$ & $\mathbf{2.582}$ &  \\
 &  & 12 & $1.994$ & $1.708$ & $1.567$ & $1.401$ & $1.306$ & $1.264$ & $\mathbf{1.221}$ \\
 &  & 18 & $1.496$ & $1.297$ & $1.096$ & $0.8972$ &  & $0.6476$ & $\underline{\mathbf{0.5925}}$ \\
\addlinespace
Salinas & $10^{-2}$ & 6 & $6.445$ & $5.172$ & $4.741$ & $\mathbf{4.641}$ & $4.707$ & $4.663$ &  \\
 &  & 12 & $3.686$ & $2.804$ & $2.53$ & $2.36$ & $2.151$ & $2.032$ & $\mathbf{1.985}$ \\
 &  & 18 & $2.797$ & $1.923$ & $1.462$ & $1.104$ & $0.871$ & $0.6497$ & $\underline{\mathbf{0.501}}$ \\
\addlinespace
Pavia University & $10^{-1}$ & 6 & $4.708$ & $4.359$ & $4.197$ & $4.185$ & $\mathbf{4.181}$ & $4.185$ &  \\
 &  & 12 & $3.89$ & $3.291$ & $3.064$ & $2.818$ & $2.607$ & $2.473$ & $\mathbf{2.339}$ \\
 &  & 18 & $3.279$ & $2.657$ & $2.275$ & $1.827$ & $1.363$ & $0.9926$ & $\underline{\mathbf{0.6104}}$ \\
\addlinespace
ERA5, four-way & $10^{-2}$ & 6 & $2.012$ & $1.984$ & $1.974$ & $1.971$ & $\mathbf{1.968}$ & $1.971$ &  \\
 &  & 12 & $1.816$ & $1.738$ & $1.69$ & $1.628$ & $1.59$ & $1.56$ & $\mathbf{1.542}$ \\
 &  & 18 & $1.669$ & $1.556$ & $1.449$ & $1.282$ & $1.08$ & $0.8753$ & $\underline{\mathbf{0.6681}}$ \\
\addlinespace
ERA5, five-way & $10^{-2}$ & 6 & $3.236$ & $2.974$ & $2.942$ & $2.896$ & $2.862$ & $\mathbf{2.858}$ &  \\
 &  & 12 & $2.434$ & $2.265$ & $2.167$ & $2.081$ & $2.051$ & $2.024$ & $\mathbf{2.009}$ \\
 &  & 18 & $2.18$ & $2.048$ & $1.895$ & $1.729$ &  & $1.311$ & $\underline{\mathbf{1.152}}$ \\
\addlinespace
India rainfall & $1$ & 6 & $34.72$ & $34.68$ & $\mathbf{34.66}$ & $34.67$ & $34.69$ & $34.68$ &  \\
 &  & 12 & $34.39$ & $34.36$ & $\mathbf{34.3}$ & $34.31$ & $34.37$ & $34.41$ & $34.35$ \\
 &  & 18 & $34.25$ & $\underline{\mathbf{34.24}}$ & $\underline{\mathbf{34.24}}$ & $34.48$ &  & $34.47$ & $34.49$ \\
\addlinespace
UCI by day & $10^{-2}$ & 6 & $0.6458$ & $0.6622$ & $\mathbf{0.6259}$ & $0.8056$ & $0.6729$ & $0.6962$ &  \\
 &  & 12 & $0.6742$ & $0.6352$ & $0.6532$ & $\mathbf{0.5955}$ & $0.8077$ & $0.6445$ & $0.6547$ \\
 &  & 18 & $\underline{\mathbf{0.5548}}$ & $1.212$ & $0.6803$ & $0.632$ &  & $0.7459$ & $0.6427$ \\
\addlinespace
UCI, five-way & $10^{-4}$ & 6 & $\mathbf{5.636}$ & $5.667$ & $5.675$ & $5.815$ & $5.748$ & $5.912$ &  \\
 &  & 12 & $\underline{\mathbf{5.525}}$ & $6.11$ & $5.789$ & $5.74$ & $5.717$ & $5.88$ & $5.843$ \\
 &  & 18 & $\mathbf{5.593}$ & $5.777$ & $5.871$ & $6.009$ &  & $5.958$ & $5.926$ \\
\addlinespace
Chicago crime & $10^{-2}$ & 6 & $\mathbf{5.63}$ & $5.653$ & $5.653$ & $5.654$ & $5.654$ & $5.653$ &  \\
 &  & 12 & $\mathbf{5.606}$ & $5.616$ & $5.616$ & $5.617$ & $5.619$ & $5.619$ & $5.622$ \\
 &  & 18 & $\underline{\mathbf{5.605}}$ & $5.622$ & $5.625$ & $5.632$ & $5.624$ & $5.632$ & $5.632$ \\
\bottomrule
\end{tabular}
}
\end{table}

\paragraph{The ablation}
The ablation runs at the smallest $s'$ that reaches each of BF's targets, and at $s'=s$ for $s\in\{6,12,18\}$ in the second experiment.
Its rate rule runs once per band, on its one start, so it has $0.54$ to $0.63$ times BF's tuning runs per tensor; BF's other runs tune its fitted-CP start.
Split by the start BF kept, BF is below the ablation at $88$ of $107$ points from its random start and at $82$ of $105$ from the fitted CP.
\Cref{tab:ablation} gives the counts behind \cref{fig:ablation} by BF's core share, with HHD alongside, \cref{tab:ablationtensors} by tensor, and \cref{tab:ablationexp2} at equal factor storage, by degree.

\begin{table}[!htbp]
\caption{Binary Facet (BF) against a rank-one core at matched parameter counts, grouped by BF's core share, the fraction $|\Omega_t|/(sn+|\Omega_t|)$ of BF's parameters held by its core. BF points: the BF points in the group. BF lower: how many of them have a lower best-fit test loss than their matched point. Median margin: the median of $1-L_{\mathrm{BF}}/L$, where $L$ is the matched point's best-fit test loss; it is positive when BF is lower. Extra parameters: the median of how many more parameters, in percent, the matched ablation point stores than BF. The rank-one core columns compare BF with its ablation, and the HHD columns with HHD in its authors' normalized forms.}
\label{tab:ablation}
\centering\resizebox{\textwidth}{!}{\begin{tabular}{lrrrrrr}
\toprule
 & & \multicolumn{3}{c}{rank-one core (ablation)} & \multicolumn{2}{c}{HHD} \\
\cmidrule(lr){3-5}\cmidrule(lr){6-7}
BF's core share & BF points & BF lower & median margin & extra parameters & BF lower & median margin \\
\midrule
$<$ 1\% & 61 & 33 & 0.14\% & 16.2\% & 41 & 0.35\% \\
1--3\% & 59 & 51 & 6.9\% & 11.4\% & 47 & 3.8\% \\
3--10\% & 46 & 43 & 5.3\% & 5.9\% & 40 & 3.8\% \\
10--30\% & 35 & 33 & 10.2\% & 2.5\% & 28 & 6.3\% \\
$\ge$ 30\% & 11 & 10 & 19.8\% & 1.6\% & 10 & 20.6\% \\
\midrule
all & 212 & 170 & 4.9\% & 9.6\% & 166 & 3.8\% \\
\bottomrule
\end{tabular}
}
\end{table}

\begin{table}[!htbp]
\caption{Binary Facet (BF) against the ablation at matched parameter counts, by tensor and BF's core share.
A cell counts the points in that range of core share at which BF's best-fit test loss is below its matched ablation point's, out of the BF points there, and is blank where there are none.
The last two columns count every point, in the best-fit and seed-mean readings.}
\label{tab:ablationtensors}
\centering\small
\begin{tabular}{lrrrrrrr}
\toprule
 & \multicolumn{5}{c}{BF's core share} & \multicolumn{2}{c}{all} \\
\cmidrule(lr){2-6}\cmidrule(lr){7-8}
tensor & $<$ 1\% & 1--3\% & 3--10\% & 10--30\% & $\ge$ 30\% & best fit & seed mean \\
\midrule
Amino acids &  & 7/7 & 8/8 & 3/3 & 3/3 & 21/21 & 21/21 \\
Indian Pines & 1/5 & 7/7 & 4/4 & 4/4 & 1/1 & 17/21 & 17/21 \\
Salinas & 4/7 & 8/8 & 3/3 & 3/3 & 1/1 & 19/22 & 18/22 \\
Pavia University & 6/10 & 6/6 & 2/2 & 3/3 & 1/1 & 18/22 & 18/22 \\
ERA5, four-way & 9/12 & 5/5 & 3/3 & 2/2 & 1/1 & 20/23 & 20/23 \\
ERA5, five-way &  & 2/5 & 7/7 & 6/6 & 1/1 & 16/19 & 16/19 \\
India rainfall &  & 2/5 & 7/7 & 6/6 & 0/1 & 15/19 & 16/19 \\
UCI by day & 4/5 & 5/7 & 3/5 & 3/4 &  & 15/21 & 12/21 \\
UCI, five-way & 5/5 & 7/7 & 4/4 & 3/3 & 2/2 & 21/21 & 21/21 \\
Chicago crime & 4/17 & 2/2 & 2/3 & 0/1 &  & 8/23 & 15/23 \\
\midrule
all & 33/61 & 51/59 & 43/46 & 33/35 & 10/11 & 170/212 & 174/212 \\
\bottomrule
\end{tabular}

\end{table}

\begin{table}[!htbp]
\caption{Equal factor storage.
Binary Facet (BF) at degree $t$ against the ablation with $s'=s$ stored columns, over $s\in\{6,12,18\}$ and the ten tensors.
The first two rows count the cells at which BF's test loss is below the ablation's, in each reading, and the last gives the median of $1-L_{\mathrm{BF}}/L$, with $L$ the ablation's best-fit test loss.}
\label{tab:ablationexp2}
\centering\small
\begin{tabular}{lrrrrr}
\toprule
$t$ & 2 & 3 & 4 & 6 & 8 \\
\midrule
BF below, best fit & 28/30 & 28/30 & 29/30 & 28/30 & 19/20 \\
BF below, seed mean & 28/30 & 28/30 & 28/30 & 28/30 & 20/20 \\
median margin, best fit & 7.5\% & 11.8\% & 12.8\% & 12.6\% & 19.1\% \\
\bottomrule
\end{tabular}

\end{table}

\FloatBarrier
\bibliographystyle{siamplain}
\bibliography{refs}

\end{document}